\documentclass{amsart}
\usepackage[margin=1in]{geometry}
\usepackage{amsmath,amsthm,amssymb}
\usepackage{amssymb,amsfonts}
\usepackage{amsthm}
\usepackage[all,arc]{xy}
\usepackage{enumerate}
\usepackage{mathrsfs}
\usepackage{parskip}
\usepackage{stmaryrd}
\usepackage{amsthm}
\usepackage{xcolor}
\usepackage{tikz}
\usepackage{subcaption}
\usepackage{url}
\usepackage{tikz-cd}
\usepackage{setspace}
\usepackage{hyperref}

\usepackage[capitalize,nameinlink]{cleveref}

\newtheorem{thm}{Theorem}[section]
\newtheorem{cor}[thm]{Corollary}
\newtheorem{prop}[thm]{Proposition}
\newtheorem*{prop*}{Proposition}
\newtheorem{lemma}[thm]{Lemma}

\newtheorem{remark}[thm]{Remark}
\theoremstyle{definition}
\newtheorem{defn}[thm]{Definition}

\newtheorem{con}[thm]{Construction}
\newtheorem{assum}[thm]{Assumption}
\newtheorem{example}[thm]{Example}
\newtheorem{exmps}[thm]{Examples}
\newtheorem{notn}[thm]{Notation}

\newtheorem{observation}[thm]{Observation}

\theoremstyle{remark}
\newtheorem{rem}[thm]{Remark}

\renewcommand{\sl}{\mathfrak{sl}}
\newcommand{\w}{\underline{w}}
\newcommand{\x}{\underline{x}}
\newcommand{\y}{\underline{y}}
\newcommand{\Id}{\text{Id}}
\newcommand{\id}{\text{id}}
\renewcommand{\v}{\underline{v}}

\makeatletter
\let\c@equation\c@thm
\makeatother
\numberwithin{equation}{section}

\newcommand{\asl}{\widetilde{\mathfrak{sl}}}
\newcommand{\sbimmult}{\mathbb {SB}\text{im}^{\text{mult}}}
\newcommand{\sbimadd}{\mathbb {SB}\text{im}^{\text{add}}}

\newcommand{\CC}{\mathbb{C}}

\title{Multiplicative Soergel Bimodules for $\asl_2$}

\author[Katherine Li, Tatiana Medved, Julia Meng]{
  Katherine Li, Tatiana Medved, Julia Meng
}

\date{August 2026}

\begin{document}

\begin{abstract}

Soergel and later Elias and Williamson proved categorification theorems for Soergel bimodules, defined for any fixed Coxeter system $(W, S)$ and representation $V\cong \mathbb C^n$ of the Coxeter system under certain conditions. These additive Soergel bimodules are linked to the cohomology rings of certain varieties. As seen in the work of Eberhardt, one can replace the cohomology with the corresponding $K$-theory to define a new, multiplicative class of Soergel bimodules. Specifically, we replace the affine space $V^*$ with a torus $V'\cong(\mathbb C^\times)^n$ with a $W$-action. We give a completely algebraic description of a version of this category for the Weyl group $W = I_2(\infty)$ associated to the affine Lie algebra $\asl_2$ and discuss various properties for decompositions of objects in the category. In particular, we show that the category is not Krull-Schmidt.
\end{abstract}

\maketitle

{
  \setlength{\parskip}{0pt}
  \tableofcontents
}

\section{Introduction}

Soergel bimodules are algebraic objects introduced by Wolfgang Soergel in the 1990s, defined for a Coxeter system $(W,S)$ and a representation $V$ of $W$ under certain hypotheses. For the geometric representation $V$, there is an algebra isomorphism between the split Grothendieck group of the category $\sbimadd$ and the Hecke algebra, with a $\mathbb Z[v,v^{-1}]$-basis $\{[B_w] \mid w\in W\}$ of classes of indecomposable Soergel bimodules corresponding to the Kazhdan-Lusztig basis $\{b_w \mid w \in W\}$ of the Hecke algebra \cite{IntroToSBim}. Using this categorification, Soergel bimodules yield an alternative, more combinatorial approach to Kazhdan-Lusztig theory; Elias and Williamson used them to prove the Kazhdan-Lusztig positivity conjecture for arbitrary Coxeter systems \cite{elias2014hodge}. 

In the additive case, $R$ is the graded ring of polynomial functions on $V^*\cong\mathbb C^n$ for some $n\in\mathbb N$. In the multiplicative case, we replace $V^*$ with the torus $V'=(\mathbb C^\times)^n$. We consider a particular case of Coxeter system: the Weyl group $W = I_2(\infty)$ associated to the affine Lie algebra $\asl_2$, and take $V  \cong \CC^\times$ and $R = \CC[z, z^{-1}]$, without grading. When defining an action of the affine group $W$ on $R$, we specialize at root of unity $\zeta$ of order $l$. As a result, the $W$ action has finite image, mimicking what would happen if the base field had prime characteristic. We use the technique of Abe in \cite{Abe_2021} which uses a category containing the additive graded Soergel bimodules, and define similar categories $\mathcal{C}$ and $\sbimmult$ without grading. Our goal is to examine the resulting decompositions and classify the indecomposable objects of $\sbimmult$ in this setting.

We are able to adapt notions from the additive case, including a left $R$-basis for the Bott-Samelson $B_s$ before localization and a left $Q$-basis for $B_s\otimes_{R} Q$ after localization (\hyperref[lem:cidcsbasis]{Lemma~\ref*{lem:cidcsbasis}} and \hyperref[lem:csdsbasis]{Lemma~\ref*{lem:csdsbasis}}). We use this to establish generalizable preliminaries and explicitly compute the decomposition of Bott-Samelson bimodules up to length 3. We show that $\sbimmult$ is not Krull-Schmidt by exhibiting two decompositions into indecomposables that are not equivalent up to permutation and isomorphism in \hyperref[sec:krull-schmidt]{Section~\ref*{sec:krull-schmidt}}.

We also study endomorphism rings of objects in $\sbimmult$. Following the presentation in Abe \cite{Abe_2021}, we verify that the \textit{light leaves} form bases for $\mathrm{Hom}_{\mathcal{C}}(BS(\w), R)$. We present an adjunction map between morphism spaces that allows us to describe $\text{Hom}_{\mathcal C}(BS(\w), BS(\x))$ in terms of the adjunction map and the light leaves, and use this to describe how the multiplicative Bott-Samelsons can decompose. 

\subsection{Organization}
In \hyperref[sec:additive]{Section~\ref*{sec:additive}}, we provide preliminaries on Bott-Samelson bimodules, and define Soergel bimodules in the classical, additive case.
In \hyperref[sec:multiplicative]{Section~\ref*{sec:multiplicative}}, we motivate and define the category $\sbimmult$ of multiplicative Soergel bimodules for $W$ the Weyl group of $\asl_2$: we provide a criterion for indecomposability, compute known decompositions of Bott-Samelson bimodules, and show that $\sbimmult$ fails to be Krull-Schmidt. 
In \hyperref[sec:morphisms]{Section~\ref*{sec:morphisms}}, we study morphism spaces in $\sbimmult$, adapting Abe's methods in \cite{Abe_2021} to give a computation of the endomorphism ring of $BS(\w)$ modulo lower terms.
\section{Preliminaries}
\subsection{Coxeter Systems}
\begin{defn} 
    A \textit{Coxeter system} $(W,S)$ is a group $W$ and a finite set $S \subseteq W$ of generators of $W$, which admits a presentation $$\langle s \in S \mid (st)^{m_{st}} = \id \text{ for } s,t \in S \text{ with } m_{st} <  \infty \rangle.$$

    The orders $m_{st}$ must satisfy $m_{st} = m_{ts} \in \{2, 3, \dots\} \cup  \{\infty\}$ for $s\neq t$ and $m_{ss}  =1$ for $s\in S$.

    The relations $s^2=\id$ for $s\in S$ are called the
    \textit{quadratic relations}. The relations $$\underbrace{sts\cdots}_{m_{st}} = \underbrace{tst\cdots}_{m_{st}}$$
    are called the \textit{braid relations}.
\end{defn}
Each element $w\in W$ admits an expression $\underline{w} = (s_1, \dots, s_k) \in S^k$ for some $k\in\mathbb N$, since $S$ is a generating set of $W$.
\begin{defn}
    We define the \textit{length} $\ell(w)$ of an element to be the minimal $k$ such that $w$ admits an expression of length $k$. Any expression of length $\ell(w)$ is called a \textit{reduced expression} of $w$.
\end{defn}
\begin{defn}
    The \textit{Bruhat order} on $W$ is the partial order defined by the subword property: for $x,y\in W$, we write $x\leq y$ if some reduced expression of $y$ contains a reduced expression of $x$ as a subword. Equivalently, $x\leq y$ if there exist reduced expressions
$y=s_1\ldots s_k, \: x=s_{i_1}\ldots s_{i_r}$
with $1\leq i_1<\ldots<i_r\leq k$. Throughout this paper, $\leq $ between elements of $W$ denotes Bruhat order.
\end{defn}

\begin{example}[Type $A_1$]
    \label{example:sl2-coxeter}
    This Coxeter system arises from the Weyl group of $
    \sl_2$ and has $(W,S) = (\{\id, s\}, \{s\})$ with $\ell(\id) = 0$ and $\ell(s) = 1$. 
\end{example}

\begin{example}[Type $I_2(\infty)$]
    \label{example:asl2-coxeter}
    This Coxeter system, arising as the Weyl group of $\asl_2$, has $(W,S) =\\ (\{\id, s, t, st, ts, sts, tst, \ldots\}, \{s,t\})$ with $m_{st}=\infty$.

    There are no relations between the distinct generators, so every element has a unique reduced expression, which alternates between $s$ and $t$. For every positive integer length $k$, there are two words in $W$ with length $k$, as $$\ell(\underbrace{sts\dots}_{k}) = \ell(\underbrace{tst\dots}_{k}) = k.$$
    
\end{example}

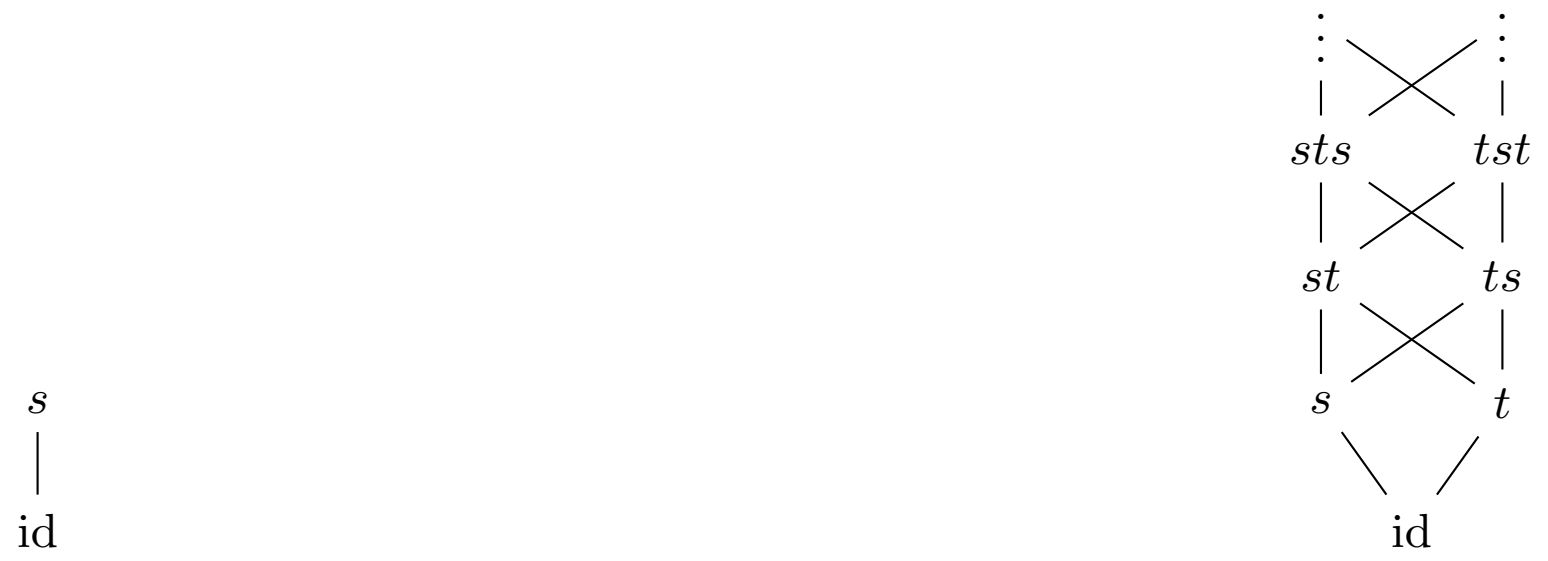
\begin{figure}[ht]
    \centering

    \begin{subfigure}[b]{0.45\textwidth}
        \centering
        \begin{tikzpicture}[scale=0.6,
            every node/.style={font=\small}]

            \node(e) at (0,0) {$\mathrm{id}$};
            \node(s) at (0,1.4) {$s$};

            \draw (e)--(s);

        \end{tikzpicture}
        \caption{$A_1$}
        \label{fig:bruhat_length_one}
    \end{subfigure}
    \hfill
    \begin{subfigure}[b]{0.45\textwidth}
        \centering
        \begin{tikzpicture}[
            scale=0.6,
            every node/.style={font=\small}
        ]

        \node (e)   at (0,0) {$\mathrm{id}$};
        \node (s)   at (-1,1.4) {$s$};
        \node (t)   at ( 1,1.4) {$t$};

        \node (st)  at (-1,2.8) {$st$};
        \node (ts)  at ( 1,2.8) {$ts$};

        \node (sts) at (-1,4.2) {$sts$};
        \node (tst) at ( 1,4.2) {$tst$};

        \node (ldots) at (-1,5.6) {$\vdots$};
        \node (rdots) at ( 1,5.6) {$\vdots$};

        \draw (e)--(s);
        \draw (e)--(t);

        \draw (s)--(st);
        \draw (s)--(ts);

        \draw (t)--(st);
        \draw (t)--(ts);

        \draw (st)--(sts);
        \draw (ts)--(sts);

        \draw (st)--(tst);
        \draw (ts)--(tst);

        \draw (sts)--(ldots);
        \draw (tst)--(rdots);
        \draw (sts)--(rdots);
        \draw (tst)--(ldots);

        \end{tikzpicture}
        \caption{$I_2(\infty)$}
        \label{fig:bruhat_infinite_dihedral}
    \end{subfigure}

    \caption{Bruhat order for two examples of Coxeter groups.}
    \label{fig:bruhat_orders}
\end{figure}
\subsection{The Additive Case}
\label{sec:additive}
Let $V$ be a finite-dimensional representation of $W$ over $\mathbb C$, where for each $s\in S$, there exist $\alpha_s\in V\setminus\{0\}$ and $\alpha_s^\vee\in V^*\setminus\{0\}$ ($V^*$ denoting the dual of $V$) such that:
\begin{itemize}
    \item $\langle \alpha_s^\vee, \alpha_s\rangle=2$,
    \item $s(v)=v-\langle \alpha_s^\vee, v\rangle\alpha_s$ for any $v\in V$,
    \item and for each $s, t$ with $m_{st}$ finite, the representation of $V$ restricted to the subgroup generated by $\{s, t\}$ is faithful and for any $w$ in the subgroup, $\text{codim }V^w=1$ iff $w$ is conjugate in $W$ to an element of $S$.
\end{itemize}
An example of such a $V$ is the geometric representation $V_{geom}$, defined as the $\mathbb C$-vector space with basis $\{\alpha_s\mid s\in S\}$, with symmetric bilinear form
\[(\alpha_s, \alpha_t)=-\cos\frac{\pi}{m_{st}},\]
and $W$-actions defined by the actions of the generators as
\[s(v)=v-2(v, \alpha_s)\alpha_s.\]

Generally, let $R$ be the symmetric algebra on $V$. The action of $W$ on $V$ naturally extends to actions of $W$ on $R$. 
For $s\in S,$ define \[R^s=\{r\in R\mid s\cdot r=r\},\]
the ring of $s$-invariants in $R$. 
Abe shows in \cite{Abe_2021} that $R=R^s\oplus \alpha_s R^s$, and indeed, this can be checked for the geometric representation as $\alpha_s$ is an $s$-antiinvariant that divides every $s$-antiinvariant.

We can define every element of $V$ to have degree 2, to make $R$ a graded ring whose grading is preserved by the action of $W$. Then we can define the following graded $R$-bimodules: 
\begin{defn}
    For $s\in S$, define \textit{Bott-Samelson} as $B_s:=R\otimes_{R^s}R (1)$, where $(1)$ denotes a downward grading shift of $1$. 
\end{defn}

\begin{defn}
    For $\x=(s_1, s_2, \ldots, s_\ell)\in S^\ell$, define the \textit{Bott-Samelson} \[BS(\x):=B_{s_1}\otimes_R B_{s_2}\otimes_R\cdots\otimes_R B_{s_\ell}.\] 
    We can equivalently write $$BS(\underline{x}) = R \otimes_{R^{s_1}} R \otimes_{R^{s_2}} \dots \otimes_{R^{s_l}}R(\ell)$$
    (note the grading shift of $\ell$). 
\end{defn}
Define $Q:=\text{Frac}(R)$. Abe shows in \cite{Abe_2021} that under the assumptions for $V$, $B_s\otimes_R Q\cong Q_{\id}\oplus Q_s$,
where for $w\in W$, $Q_w$ is defined as $Q$ as a $(Q, Q)$-bimodule with the left action being the usual multiplication in $Q$ and the right action by $q\in Q$ on $m$ defined as $m\cdot q=w(q)\cdot m$. 
Thus, the Bott-Samelsons are objects in Abe's category $\mathcal{C}'$, defined as containing objects $M$ which are graded $R$-bimodules with a localized decomposition $M\otimes_R Q=\bigoplus\limits_{w\in W} M^w_Q$ into $(Q, Q)$ bimodules
where 
\begin{itemize}
    \item $M^w_Q\neq 0$ for only finitely many $w\in W$, and
    \item for $q\in Q$ and $m\in M^w_Q$, $m\cdot q=w(q)\cdot m$.
\end{itemize}
Notably, $\mathcal{C}'$ is closed under tensor product over $R$, as $(M\otimes_R N)^w_{Q}=\bigoplus\limits_{xy=w} M^x_Q\otimes_Q N^y_Q$, and the grading adds. We define $M^w$ to be the image of $M\otimes_R 1$ in $M^w_Q$. In this category, a morphisms $\phi: M\rightarrow N$ are $R$-bimodule homomorphisms of degree zero that induce $\phi\otimes_R \Id_Q$ on $M\otimes_R Q$ mapping $M^w_Q$ to $N^w_Q$ for all $w\in W$. We define the category $\sbimadd$ to be the full subcategory of $\mathcal{C}'$ containing all the Bott-Samelsons and the closure under taking finite direct sums, grading shifts, and direct summands.

\begin{defn}
    For $M \in \mathcal{C'}$, we define $\mathrm{supp}(M) = \{w \in W \mid M^w _Q \neq 0\}$. 
\end{defn}

We also define $R_w$, taking $R$ as an $R$-bimodule with a twisted right action: 
$$f \cdot r = fr, \qquad r \cdot f = w(f)r.$$

We are interested in classifying the indecomposable objects in $\sbimadd$. The restrictions on morphisms in $\mathcal{C'}$ restrict how objects of $\sbimadd$ can decompose. In particular, the category $\sbimadd$ is Krull-Schmidt (\hyperref[sec:krull-schmidt]{Section~\ref*{sec:krull-schmidt}}). 
In \cite{Abe_2021}, Abe proved the following categorification theorem:
\begin{thm}
    \label{thm:abeindecomposable}
    For $w\in W$, there exists a unique indecomposable object $B(w)\in\mathbb{SB}\text{im}^\text{add}$ (up to isomorphism) such that $\mathrm{supp}_W(B(w))\subseteq\{x\in W\mid x\leq w\}$ and $B(w)^w\cong R_w(\ell(w))$. 
    Moreover, every object in $\sbimadd$ can be written as the direct sum of grading shifts of these $B(w)$'s. Specifically, for a reduced expression $\w$ of $w\in W$,
    \[BS(\w)=B(w)\oplus \bigoplus\limits_{y< w, n\in \mathbb Z} B(y)(n)^{m_{n, y}}\]
    where $n$ denotes the grading shift and $m_{n, y}\in\mathbb N$ denotes the multiplicity of $B(y)(n)$.
\end{thm}

\begin{example}
        In the $\sl_2$ case (\hyperref[example:sl2-coxeter]{Example~\ref*{example:sl2-coxeter}}), the bimodules $R$ and $B_s$ are indecomposable Soergel bimodules. It can be shown that $$BS(\underline{ss}) = B_s \otimes_R B_s \cong B_s(1) \oplus B_s(-1).$$
    Thus $\{R, B_s\}$ are representatives of all the indecomposable objects in $\sbimadd$, up to grading shift and isomorphism.
\end{example}

\begin{exmps}
    For the geometric represetation in the $\asl_2$ case (\hyperref[example:asl2-coxeter]{Example~\ref*{example:asl2-coxeter}}), it can be shown that the object $BS(st)$ is indecomposable, so we write $$B(st) := BS(st).$$

    It can also be shown that $BS(sts)$ decomposes as $$BS(sts) \cong B(sts) \oplus B_s,$$ for an indecomposable object $B(sts)$ in $\sbimadd$.

    By \hyperref[thm:abeindecomposable]{Theorem~\ref*{thm:abeindecomposable}} and the Krull-Schmidt property of $\sbimadd$, the set of indecomposable objects in $\sbimadd$ is $$\{B(w) \mid w \in W\},$$ up to grading shift and isomorphism.

\end{exmps}

Our question now is what happens when $V$ is changed.
\section{The Multiplicative Case}
\label{sec:multiplicative}

 In the additive case, $R$ is the graded ring of polynomial functions on $V^*\cong\mathbb C^n$ for some $n\in\mathbb N$. In the multiplicative case, we replace $V^*$ with the torus $V'=(\mathbb C^\times)^n$. In our case, we take $R=\mathbb C[z, z^{-1}]$ and $W=\langle s, t\mid s^2=t^2=1\rangle$, arising as the Weyl group of $\asl_2$. We take a non-faithful action of $W$ on $R$, defined by \[s(z)=z^{-1}, \qquad s(z^{-1})=z\]
\[t(z)=\zeta z^{-1}, \qquad t(z^{-1})=\zeta^{-1}z\]
where $\zeta\neq 1$ is a root of unity of order $l$, for some $l\in \mathbb N\setminus\{1\}$. This way, the set of elements that act trivially on $R$ are $\{(st)^{lk}, (ts)^{lk}\}_{k\in\mathbb Z}$. 
\begin{remark}
    This is a specific case of a choice of $W$ and how $W$ acts on a ring $R$. Multiplicative Soergel bimodules can be defined in general for $\sl_n$ and $\asl_n$ for general $n$, and Lemmas 3.4-3.10 below make general statements under \hyperref[assump:assump]{Assumption~\ref*{assump:assump}} on how $W$ acts on $R$, which we will see is satisfied by our $\asl_2$ case.
\end{remark}
\begin{remark}
    Note that $R$ is $\mathbb Z$-graded, by the degree of each monomial. However, the $W$-actions do not preserve grading. Therefore, we forget the grading, and thus our morphisms are not restricted by degree.
\end{remark}
Without grading, we define our Bott-Samelsons by $B_s = R \otimes_{R^s}R$ for $s\in S$ and 
\[BS(\w)=B_{s_1}\otimes_R B_{s_2}\otimes_R\cdots\otimes_R B_{s_\ell}\]
for expression $\w=(s_1, s_2, \ldots, s_\ell)\in S^\ell$.

In our $\asl_2$ case, $R^s$ has $\{z^a+(z^{-1})^a\mid a\geq 0\}$ as a $\mathbb C$-basis. Inductively, it can be shown that $R^s=\mathbb{C}[z+z^{-1}]$. Moreover, the set of $s$-antiinvariants has $\{z^a-(z^{-1})^a\mid a\geq 1\}$ as a $\mathbb C$-basis. Therefore, $R=R^s\oplus (z-z^{-1})R^s$ is a direct sum writing of $R$ as $s$-invariant and $s$-antiinvariants. Similarly, $R^t=\mathbb{C}[z+\zeta z^{-1}]$ and $R=R^t\oplus (z-\zeta z^{-1})R^t$ is a direct sum writing of $R$ as $t$-invariants and $t$-antiinvariants. Thus, in $\asl_2$ we write the generators of the antiinvariants \[x_s := z-z^{-1}, \qquad x_t := z-\zeta z^{-1}.\]
We can work more generally with the following assumption, which our choice of actions of $\asl_2$ on $R=\mathbb C[z, z^{-1}]$ satisfy.
\begin{assum}
    \label{assump:assump}
    For Lemmas 3.4-3.10, we consider $R$ a commutative $\mathbb C$-domain and let $Q=\text{Frac}(R)$, and $W$ a Weyl group acting by $\mathbb C$-algebra automorphisms. For each $s\in S$, assume there is an nonzero $x_s\in R$ such that $s(x_s)=-x_s$, and $R=R^s\oplus x_sR^s$. In particular, $\{1, x_s\}$ is an $R^s$-basis for $R$.
\end{assum}
\begin{lemma}
    The Bott-Samelson $BS(\underline{ss}):=B_s\otimes_R B_s$ can be decomposed as $BS(\underline{ss})\cong B_s\oplus B_s$.
\end{lemma}
\begin{proof} We compute
\begin{align*}BS(\underline{ss})&=B_s\otimes_R B_s\\
    &=R\otimes_{R^s}R\otimes_{R^s} R\\
    &=R\otimes_{R^s}(R^s\oplus x_sR^s)\otimes_{R^s} R\\
    &=R\otimes_{R^s}R^s\otimes_{R^s}R\oplus R\otimes_{R^s}x_sR^s\otimes_{R^s}R\\
    &\cong R\otimes_{R^s}R\oplus R\otimes_{R^s}R\\
    &=B_s\oplus B_s.
\end{align*} 
\end{proof}
\begin{lemma}
    \label{lem:cidcsbasis}
    For $s\in S$, $B_s$ is a free left (respectively, right) $R$-module of rank 2. Specifically, it has basis elements 
    \[c_{\id}:=1\otimes_{R^s}1,\quad c_s:=\frac{1}{2}(x_s\otimes_{R^s} 1+1\otimes_{R^s}x_s)\]
    that satisfy 
    \[c_{\id}\cdot r=s(r)\cdot c_{\id}+\partial_s(r)\cdot c_s, \quad c_s\cdot r=r\cdot c_s, \quad r\cdot c_{\id}=c_{\id}\cdot s(r)+c_s\cdot \partial_s(r)\]
    for all $r\in R$, where we define $\partial_s(r)=\frac{r-s(r)}{x_s}\in R^s\subseteq R$.
\end{lemma}
\begin{proof}
    First, observe that $s(r-s(r))=s(r)-s(s(r))=s(r)-r$, so $r-s(r)$ is indeed $s$-antiinvariant. By \hyperref[assump:assump]{Assumption~\ref*{assump:assump}}, $x_s$ divides every $s$-antiinvariant. This means $\partial_s(r)$ indeed maps $R$ to $R^s\subseteq R$. Then, we can verify the actions hold for $r\in R^s$ and $r=x_s$, from which it follows that they hold for all $r\in R^s\oplus x_sR^s=R$. Since $B_s$ is generated by $c_{\id}$, every element of $B_s$ may be written as a finite sum $\sum\limits_{i} a_i\cdot c_{\id}\cdot b_i$ for $a_i, b_i\in R$. Then, the action rules show we can write this as a sum of left (respectively, right) actions on $c_{\id}$ and $c_s$. It remains to show $R$-independence. To see this, we observe that since $\{1, x_s\}$ form an $R^s$-basis for $R$, we have 
   $\{1\otimes_{R^s} 1, 1\otimes_{R^s}x_s, x_s\otimes_{R^s}1, x_s\otimes_{R^s}x_s\}$ as a left (respectively, right) $R^s$ basis for $B_s$. Then, for $r_1, r_2\in R$, we can write $r_1=f_1+x_sg_1$, $r_2=f_2+x_sg_2$ with $f_1, g_1, f_2, g_2\in R^s$, so
   \begin{align*}
       r_1c_{\id}+r_2c_s&=(f_1+x_sg_1)(1\otimes 1)+(f_2+x_sg_2)\frac{1}{2}(x_s\otimes 1+1\otimes x_s)\\
       &=(f_1+\frac{g_2}{2}x_s^2)(1\otimes 1)+(\frac{f_2}{2}+g_1)(x_s\otimes 1)+\frac{f_2}{2}(1\otimes x_s)+\frac{g_2}{2}(x_s\otimes x_s).
   \end{align*}
   Since $x_s$ is $s$-antiinvariant, $x_s^2$ is $s$-invariant. Therefore, $r_1c_{\id}+r_2c_s=0$ gives 
   \[f_1+\frac{g_2}{2}x_s^2=\frac{f_2}{2}+g_1=\frac{f_2}{2}=\frac{g_2}{2}=0,\]
   so $r_1=r_2=0$. The calculations on the right are analogous. Therefore, we indeed have $\{c_{\id}, c_s\}$ as a left (respectively, right) $R$-basis for $B_s$.
\end{proof}
\begin{cor}
    \label{cor:3.5}
    The Bott-Samelsons are free as left (respectively, right) $R$-modules, and they are torsion-free ($R$ is a domain).
\end{cor}
\begin{lemma}
    \label{lem:csdsbasis}
    For $s\in S$, $B_s\otimes_R Q$ is a free left (respectively, right) $Q$-module of rank 2. Specifically, it has basis elements
    \[c_{s}=\frac{1}{2}(x_s\otimes_{R^s} 1+1\otimes_{R^s}x_s), \quad d_s=\frac{1}{2}(x_s\otimes_{R^s} 1-1\otimes_{R^s}x_s)\]
    that satisfy
    \[c_s\cdot q=q\cdot c_s, \quad d_s\cdot q=s(q)\cdot d_s\]
    for all $q\in Q$. Therefore, $B_s\otimes_R Q\cong Q_{\id}\oplus Q_s$.  
\end{lemma}
\begin{proof}
    We follow a similar strategy as in \hyperref[lem:cidcsbasis]{Lemma~\ref*{lem:cidcsbasis}} to show we indeed have a $Q$-basis $\{c_s, d_s\}$, and that they satisfy the actions above. Thus $B_s\otimes_R Q \cong Qc_s\oplus Qd_s$, and the action rules tell us that $Qc_s\cong Q_{\id}$ and $Qd_s\cong Q_s$, so $B_s\otimes_R Q\cong Q_{\id}\oplus Q_s$.
\end{proof}
\begin{defn}
    We define a new category $\mathcal{C}$ containing objects $M$ which are $R$-bimodules with a localized decomposition $M\otimes_R Q=\bigoplus\limits_{w\in W} M^w_Q$ as $(Q, Q)$ bimodules
such that 
\begin{itemize}
    \item $M^w_Q\neq 0$ for only finitely many $w$, and
    \item for $q\in Q$ and $m\in M^w_Q$, $m\cdot q=w(q)\cdot m$.
\end{itemize}
We again define $M^w$ to be the image of $M\otimes_R 1$ in $M^w_Q$. In this category, a morphisms $\phi: M\rightarrow N$ are $R$-bimodule homomorphisms that induce $\phi\otimes_R \Id_Q$ on $M\otimes_R Q$ mapping $M^w_Q$ to $N^w_Q$ for all $w\in W$.
\end{defn}
\noindent Once again, $\mathcal{C}$ is closed under tensor product over $R$ by $(M\otimes_R N)^w_{Q}=\bigoplus\limits_{xy=w} M^x_Q\otimes_Q N^y_Q$. Note that $\mathcal C$ is the ungraded analogue of $\mathcal C'$, defined for the given ring $R$ and its specified $W$-action. From \hyperref[lem:csdsbasis]{Lemma~\ref*{lem:csdsbasis}}, we know that for our representation of $W=\asl_2$, the Bott-Samelsons are indeed objects in $\mathcal{C}$. Thus we may define $\sbimmult$ to be the full subcategory of $\mathcal{C}$ containing all the Bott-Samelsons and the closure under taking finite direct sums and direct summands. We now look at how objects of $\sbimmult$ decompose.
\subsection{A Criterion For Decompositions}
\label{subsec:3.1}
\begin{lemma}
    For $M\in \sbimmult$ and $\pi$ an idempotent endomorphism on $M$ in $\sbimmult$ with image $N$, $N$ is a direct summand of $M$, and therefore an object in $\sbimmult$. Specifically, $M=N\oplus \text{ker}(\pi)$.
\end{lemma}
\begin{proof}
Consider the short-exact sequence
\[0\rightarrow \text{ker}(\pi)\hookrightarrow M\xrightarrow{\pi}N\rightarrow 0.\]
This splits, since $\pi\vert_N: N\rightarrow M$ has the property that $\pi\circ \pi\vert_N$ is the identity on $N$.
\end{proof}
Thus every idempotent endomorphism corresponds to a direct summand. The converse holds as well: given a direct summand $N$ of $M$, we have an idempotent element in $\text{End}_{\mathcal C}(M)$ that is the projection onto $N$. Thus, to find decompositions of objects in $\sbimmult$, we look at the idempotent endomorphisms.
\begin{lemma}
    \label{lem:existence}
    Every Bott-Samelson has a finite decomposition into indecomposable objects in $\mathcal{C}$.
\end{lemma}
\begin{proof}
    By \hyperref[cor:3.5]{Corollary~\ref*{cor:3.5}}, every direct summand $M$ of a Bott-Samelson is finitely-generated as a torsion-free left $R$-module. Thus we get\[\dim_Q (Q\otimes_RM)=\text{rank}_{R}(M).\]
    So if $M=M'\oplus M''$ is a nontrivial decomposition of $M$, both summands must have strictly smaller positive ranks. Induction on rank therefore gives a finite decomposition of any Bott-Samelson into indecomposables.
\end{proof}
For the remainder of \hyperref[subsec:3.1]{Section~\ref*{subsec:3.1}}, and for all of \hyperref[subsec:3.2]{Section~\ref*{subsec:3.2}} and \hyperref[sec:krull-schmidt]{Section~\ref*{sec:krull-schmidt}}, we analyze decompositions in our specific case of $R=\mathbb C[z, z^{-1}]$.
\begin{prop}
    We view $R\otimes_{\mathbb C}R\cong \mathbb C[z_1^{\pm1}, z_2^{\pm1}]$ by $f(z)\otimes_{C}g(z)\mapsto f(z_1)g(z_2)$. Then, for $w\in W$, the kernel of the map
    \begin{align*}
        R \otimes_\mathbb C R &\longrightarrow R_w \\
        a\otimes_\mathbb C b &\longmapsto a\cdot w(b)\end{align*}
    corresponds to the ideal $I_w:=\langle z_1 - w^{-1}(z_2)\rangle\subseteq \mathbb C[z_1^{\pm1}, z_2^{\pm1}].$
\end{prop}
\begin{proof}
    First, $z_1-w^{-1}(z_2)\in \mathbb C[z_1^{\pm1}, z_2^{\pm1}]$ corresponds to $z\otimes_\mathbb C 1 - 1\otimes_\mathbb C w^{-1}(z)$ which is clearly in the kernel. Conversely, suppose $\sum \limits_i a_i(z)\otimes_\mathbb C b_i(z)$ is in the kernel, i.e. 
    \[\sum\limits_i a_i(z)b_i(w(z))=\sum\limits_i a_i(z)w(b_i(z))=0.\]
    The element $\sum \limits_i a_i(z)\otimes_\mathbb C b_i(z)\in R\otimes_{C} R$ corresponds to $\sum \limits_i a_i(z_1)b_i(z_2)\in \mathbb C[z_1^{\pm1}, z_2^{\pm1}]$. We modulo out by $I_w$ by substituting in $z_1=w^{-1}(z_2)$, so that
    \begin{align*}
        \sum \limits_i a_i(z_1)b_i(z_2)&=\sum \limits_i a_i(z_1)b_i(w(z_1))=0\mod I_w.
    \end{align*}
    Therefore, the kernel of this map is exactly $I_w$.
\end{proof}
\begin{defn}
    Let $M$ be an element in $\sbimmult$. We say the support $\mathrm{supp}_W(M)$ is \textit{connected} if for every $w,w' \in \mathrm{supp}_W(M)$ there exist $w_0, w_1,\ldots,w_m, w_{m+1}\in \mathrm{supp}(M)$ with $w=w_0$ and $w_{m+1}=w'$ such that for all $i\in\{0, \ldots, m\}$, $I_{w_i}+I_{w_{i+1}}\neq R \otimes_\mathbb C R$. Since
    \begin{align*}
        \frac{R \otimes_\mathbb C R}{I_{w_i}+I_{w_{i+1}}}&\cong \frac{\mathbb C[z_1^{\pm1}, z_2^{\pm1}]}{\langle z_1 - w_i^{-1}(z_2), w_i^{-1}(z_2)-w_{i+1}^{-1}(z_2)\rangle}\\
        &\cong \frac{\mathbb C[z^{\pm 1}]}{\langle w_i^{-1}(z)-w_{i+1}^{-1}(z)\rangle }\\
        &=\frac{R}{\langle w_i^{-1}(z)-w_{i+1}^{-1}(z)\rangle},
    \end{align*}
    it is equivalent to say that $1\not\in \langle w_i^{-1}(z)-w_{i+1}^{-1}(z)\rangle$.
\end{defn}
\begin{observation}
    \label{observation:connect}
    In our case, $x_s\vert (z-s(z))$ and so $w^{-1}(x_s)\vert (w^{-1}(z)-w^{-1}s(z))$ for any $w\in W$. Since $x_s=z-z^{-1}$ is not a unit of $R$, $w^{-1}(x_s)$ is not a unit either. Therefore $1\not\in I_{w}+I_{sw}$. Similarly, we can check $1\not\in I_{w}+I_{ws}, I_{w}+I_{tw}, I_w+I_{wt}.$
\end{observation}
\begin{lemma}
    \label{lem:cyclic}
    Let $M \in \sbimmult$ be a nonzero cyclic module with connected support. Then $M$ is indecomposable.  
\end{lemma}
\begin{proof}
    We have a surjective map \begin{align*}
        R \otimes_\mathbb C R &\longrightarrow M \\
        a \otimes b &\longmapsto a \cdot m \cdot b.
\end{align*}
where $m$ is the generator of $M$. We can therefore write $M \cong \frac{R \otimes_\mathbb C R}{J}$ for $J$ the kernel of the map. We then write $m\otimes_{R} 1 = \sum\limits _{w \in \mathrm{supp}(M)} m_w$, where $m_w$ is the image of $m\otimes_R 1$ in $M^w_Q$. For $\sum a_i\otimes_\mathbb C b_i \in R \otimes_\mathbb C R$, we have \begin{align*}
        \sum a_i \cdot m \cdot b_i &= 0 \\
        \iff \sum a_i \cdot m\otimes_R 1 \cdot b_i &= 0  \qquad \forall w\in W \\
        \iff (\sum a_iw(b_i)) m_w &= 0 \qquad \forall w\in W.
    \end{align*}
    Since $M$ is cyclic, $m_w\neq 0$ for all $w\in \mathrm{supp}_W(M)$. Hence $\sum a_i\otimes_{\mathbb C} b_i \in \bigcap\limits_{w \in \mathrm{supp}_W(M)} I_{w}$ if and only if $\sum a_i\otimes_{\mathbb C} b_i \in J$, i.e. \[J=\bigcap\limits_{w \in \mathrm{supp}(M)} I_{w}.\]
    Every $R\otimes_{\mathbb C} R$-endomorphism of the cyclic $R\otimes_{\mathbb C} R$-module $M\cong\frac{R\otimes_{\mathbb C} R}{J}$ corresponds to multiplication by an element of $\frac{R\otimes_{\mathbb C} R}{J}$. Every such multiplication preserves every labelled component $M_Q^w$, and is therefore an endomorphism in $\mathcal{C}$. Therefore,
    $\mathrm{End}_\mathcal C(M) \cong M \cong  \frac{R \otimes_\mathbb C R}{J}$ as rings (again we see $R\otimes_\mathbb C R$ as the ring $\mathbb C[z_1^{\pm1}, z_2^{\pm1}]$). It suffices to show this has only trivial idempotents. Assume $\bar{e} \in  \frac{R\otimes_\mathbb C R}{J}$ is an idempotent. Choose any lift $e \in R \otimes_\mathbb C R$. Then we have $e^2 - e \in J$, so for all $w\in\mathrm{supp}_W$, we get $e^2 - e \in I_{w}$. We deduce that $e_w$, denoting the image of $e$ in $\frac{R \otimes_\mathbb C R}{I_w}\cong R_w$, is idempotent. Since $R_w\cong R$ as rings and $R$ has only trivial idempotents, $e_w\in\{0, 1\}$. Now, consider any $w, w'\in\mathrm{supp}_W(M)$ with $I_{w}+I_{w'}\neq R \otimes_\mathbb C R$. We claim that $e_w = e_{w'}$. Indeed, assume $e_w = 1$, $e_{w'} = 0$. Then under the quotient maps \begin{align*}
       \frac{R \otimes_\mathbb C R}{I_{w}}&\longrightarrow \frac{R \otimes_\mathbb C R}{I_{w} + I_{w'}} \\
        \frac{R \otimes_\mathbb C R}{I_{w'}}&\longrightarrow \frac{R \otimes_\mathbb C R}{I_{w} + I_{w'}}
    \end{align*} 
    we have $\overline{e_{w}} = 1 \neq 0 = \overline{e_{w'}} \in \frac{R \otimes_\mathbb C R}{I_{w} + I_{w'}}$ since $\frac{R \otimes_\mathbb C R}{I_{w} + I_{w'}}$ is not the zero ring, as $\mathrm{supp}_W(M)$ is connected. This is a contradiction, since $\overline{e_{w}}$ and $\overline{e_{w'}}$ are both the image of $e$ in $\frac{R\otimes_\mathbb C R}{I_w+I_{w'}}$. Therefore, $e_w=e_{w'}$ whenever $I_{w}+I_{w'}\neq R \otimes_\mathbb C R$. Hence if the support of $M$ is connected, all the $e_w$'s are the same and either $0$ or $1$, which implies $\bar{e}$ is trivial in $\mathrm{End}_\mathcal C(M)$. Therefore $M$ is indecomposable.
\end{proof}
\subsection{Known Decompositions}
\label{subsec:3.2}
\begin{prop}
    \label{prop:indecomp}
    $B_s$ and $B_t$ are indecomposable.
\end{prop}
\begin{proof}
    These are cyclic modules, with support $\{\id, s\}$ and $\{\id, t\}$, respectively (\hyperref[lem:csdsbasis]{Lemma~\ref*{lem:csdsbasis}}). From \hyperref[observation:connect]{Observation~\ref*{observation:connect}}, these supports are both connected. Therefore, \hyperref[lem:cyclic]{Lemma~\ref*{lem:cyclic}} means they are indecomposable.
\end{proof}
\begin{prop}
    $BS(st)$ and $BS(ts)$ are indecomposable.
\end{prop}
\begin{proof}
    From \hyperref[lem:csdsbasis]{Lemma~\ref*{lem:csdsbasis}} and taking tensor product, these have supports $\{\id, s, t, st\}$ and $\{\id, t, s, ts\}$ respectively and therefore have connected supports by \hyperref[observation:connect]{Observation~\ref*{observation:connect}}. They are also cyclic, since $R^s$ and $R^t$ together generate all of $R$. \hyperref[lem:cyclic]{Lemma~\ref*{lem:cyclic}} finishes.
\end{proof}
We now look at $BS(sts)$, which is not cyclic. We specify the $W$-actions on $R$ by taking specific choices of $l$.
\begin{prop}
     For $l=2$, $BS(sts)$ is indecomposable.
\end{prop}
\begin{proof}
    See \hyperref[sec:append]{Appendix}.
\end{proof}
\begin{prop}
     For $l=3$, $BS(sts)$ is decomposable. Specifically, $BS(sts)\cong B_s\oplus (R\otimes_{R^{s, t}}R)$ is a decomposition into indecomposables, where $R^{s, t}$ denotes the subring of elements of $R$ that are both $s$-invariant and $t$-invariant.
\end{prop}
\begin{proof}
    See \hyperref[sec:append]{Appendix}.
\end{proof}
\subsection{Failure of Krull-Schmidt Property}
\label{sec:krull-schmidt}
\begin{defn}
    An additive category $\mathcal{C}$ is \textit{Krull-Schmidt} if every object $X$ in $\mathcal{C}$ has a unique decomposition into a finite direct sum of indecomposable objects, up to isomorphism and permutation of the summands.
\end{defn}
Both $\sbimadd$ and $\sbimmult$ are additive categories. Previously, we restricted morphisms between objects in $\sbimadd$ to be of degree zero, so $\mathrm{End}(R) = \CC$. In $\sbimmult$, however, the endomorphism ring $\mathrm{End(R)} = R$ is larger. This gives some intuition that $\sbimmult$ may not be Krull-Schmidt, whereas $\mathbb{SB}\text{im}^\text{add}$ is \cite{IntroToSBim}.
To verify this intuition, we construct an example of two distinct decompositions into indecomposables of an object in $\sbimmult$. We consider the specific generator $s$ in $W$ that acts on $R=\mathbb C[z, z^{-1}]$ as $s(z)=z^{-1}$, as before.
\begin{prop}
We can view $B_s$ as \begin{align*}
    B_s&\cong \{(f, g)\in R_{\id}\oplus R_s\mid f(1)=g(1), f(-1)=g(-1)\}\\
    &=\{(f, g)\in R_{\id}\oplus R_s\mid x_s\vert (f-g)\},
\end{align*} where $a(f, g)b=(abf, as(b)g)$ defines the $(R, R)$ bimodule structure. Note that the second line is equivalent as we define $x_s=z-z^{-1}\in R$, as calculated previously, which vanishes on $z=1$ and $z=-1$.
\end{prop}
\begin{proof}
    We give the inverse maps
    \begin{align*}
    f \otimes g &\mapsto (fg, fs(g))\\
    \frac{a+b}{2} \otimes 1 + \frac{a-b}{2x_s} \otimes x_s &\mapsfrom (a, b).
\end{align*}
Indeed, this bijection respects the $(R, R)$-bimodule structure and the $Q$-decomposition and thus is an isomorphism in $\mathcal{C}$.
\end{proof}
Now we consider the object \[B_s\oplus B_s\cong\left\{\begin{pmatrix}(f_1, g_1)\\(f_2, g_2)\end{pmatrix}\mid f_1, f_2\in R_{\id}, g_1, g_2\in R_s, \begin{matrix}
    f_1(1)=g_1(1),f_1(-1)=g_1(-1)\\
    f_2(1)=g_2(1), f_2(-1)=g_2(-1)
\end{matrix}\right\}\] 
in $\sbimmult$. We will show that this has a different decomposition as $N_{\lambda}\oplus N_{\lambda^{-1}}$, where we define
\[N_\lambda:= \{(h, j)\in R_\id\oplus R_s\mid h(1)=j(1), h(-1)=\lambda j(-1)\}\]
for all $\lambda\in\mathbb C^\times$. To do this, consider $\pi_{\lambda}: B_s\oplus B_s\rightarrow B_s\oplus B_s$ mapping
\[\begin{pmatrix}(f_1, g_1)\\(f_2, g_2)\end{pmatrix}\rightarrow \begin{pmatrix}
    \big((pf_1+\lambda qf_2), (1+qt_\lambda)(pg_1+qg_2)\big)\\
    \big(\lambda^{-1}(pf_1+\lambda qf_2), (1-pt_\lambda)(pg_1+qg_2)\big)
\end{pmatrix}, \]
where \[p=\frac{1+z}{2}, \quad q=\frac{1-z}{2}, \quad t_\lambda=p(1-\lambda^{-1})+q(\lambda-1).\]
Direct computation shows that $\pi_\lambda$ indeed lands in the target, that $\pi_\lambda$ is idempotent, and that it respects the $(R, R)$-bimodule structure and the localized decomposition. It is therefore a morphism in $\mathcal{C}$. Moreover, since $p(1+qt_{\lambda})+q(1-pt_{\lambda})=1$, we observe that the kernel of $\pi_\lambda$ is $\begin{pmatrix}
        (f_1, g_1)\\
        (f_2, g_2)
    \end{pmatrix}$ satisfying
\begin{align*}
    pf_1+\lambda qf_2&=0,\\
    pg_1+qg_2&=0.
\end{align*}
This is isomorphic to $N_{\lambda^{-1}}:=\{(h, j)\in R_\id\oplus R_s\mid h(1)=j(1), h(-1)=\lambda^{-1} j(-1)\}$ by $h=\lambda^{-1}f_1-f_2$, $j=g_1-g_2$ (and indeed, this isomorphism is an isomorphism in $\mathcal{C}$). We may similarly compute that \[\text{ker}(\Id_{B_s\oplus B_s}-\pi_\lambda)\cong  \{(h, j)\in R_\id\oplus R_s\mid h(1)=j(1), h(-1)=\lambda j(-1)\}=N_{\lambda}.\]
Since $\pi_\lambda$ is idempotent, we know that
\[B_s\oplus B_s=\text{ker}(\pi_\lambda) \oplus \text{ker}(\Id_{B_s\oplus B_s}-\pi_\lambda)=N_{\lambda^{-1}}\oplus N_{\lambda}.\]
Note that $N_{\lambda}$ is nontrivial: $\pi_\lambda$ is neither the identity nor the 0 map, so $N_{\lambda}\oplus N_{\lambda^{-1}}$ gives a nontrivial decomposition of $B_s\oplus B_s$. By \hyperref[prop:indecomp]{Proposition~\ref*{prop:indecomp}}, $B_s$ is indecomposable. We show in the Appendix (\hyperref[prop:nlambda]{Proposition~\ref*{prop:nlambda}}) that $N_\lambda$ is also indecomposable for any $\lambda\in\mathbb C^\times$. So to show these decompositions are indeed distinct, it suffices to check that $N_{\lambda}$ is not isomorphic to $B_s$. 
\begin{lemma}
    For $\lambda\notin\{\pm 1\}, N_{\lambda}\ncong B_s$. 
\end{lemma}
\begin{proof}
    Suppose otherwise, i.e., there is an isomorphism $\varphi: B_s\rightarrow N_{\lambda}$. Since $\varphi$ must respect the $Q$-decompositions, $\varphi$ must send $(x_s, 0)$ and $(0, x_s)$ in $B_s$ to some $(h, 0)$ and $(0, j)$ in $N_{\lambda}$, respectively. From the definition of $N_{\lambda}$, we know that $x_s\vert h$, $x_s\vert j$, so $h=rx_s$, $j=ux_s$ for some $r, u\in R$. Moreover, we know that $(x_s, 0)$ and $(0, x_s)$ are in $N_{\lambda}$. Consider $\varphi^{-1}((x_s, 0))=(f, g)\in B_s$. We have \[\varphi(rf, rg)=\varphi(r(f, g))=r\varphi(f, g)=r(x_s, 0)=(h, 0),\]
    so $(rf, rg)=(x_s, 0)$. Therefore, $rf=x_s$ and $rg=0$. Since $R$ is a domain, this tells us that $g=0$ ($x_s\neq 0$ so $r\neq 0$). Hence $(f, 0)=\varphi^{-1}((x_s, 0))\in B_s$, and thus $x_s\vert f$. Together with $rf=x_s$, this means $r$ is a unit in $R$, and $u$ is a unit similarly.
    
    Now we consider where $\varphi$ sends $(1, 1)\in B_s$. It sends $x_s(1, 1)=(x_s, 0)+(0, x_s)$ to $\varphi(x_s, 0)+\varphi(0, x_s)=(rx_s, ux_s)=x_s(r, u)$.
    Since $N_{\lambda}$ is torsion-free, this tells us that $\varphi(1, 1)=(r, u)\in N_{\lambda}$. Since $r$ and $u$ are units of $\mathbb{C}[z, z^{-1}]$, we can write $r=k_rz^{e_r}$ and $u=k_uz^{e_u}$ where $k_r, k_u\in\mathbb{C}\setminus\{0\}$ and $e_r, e_u\in\mathbb{Z}$. Then, divisibility tells us that
\[\begin{bmatrix}
    1 & -1\\
    (-1)^{e_r} & -{\lambda}(-1)^{e_u}
\end{bmatrix}\begin{pmatrix}
    k_r\\k_u\end{pmatrix}=\begin{pmatrix}0\\0\end{pmatrix}.\]
Picking $\lambda\notin\{\pm 1\}$, guarantees this $2\times 2$ matrix over $\mathbb{C}$ is invertible, giving us a contradiction.
\end{proof}
So for $\lambda\not\in\{\pm 1\}$, we get indecomposable $N_{\lambda}$ as a nontrivial direct summand of $BS(\underline{ss})\cong B_s \oplus B_s$ that is not isomorphic to the indecomposable $B_s$. Therefore, we indeed have distinct decompositions of $BS(\underline{ss})$ into indecomposables. Thus our category $\sbimmult$ is not Krull-Schmidt.
\subsection{An Existence Statement}
We return to the general setting of \hyperref[assump:assump]{Assumption~\ref*{assump:assump}}.
\begin{prop}
    For all  $w\in W$, there exists an indecomposable object $B(w)\in\sbimmult$ such that \[\mathrm{supp}_W(B(w))\subseteq\{x\in W\mid x\leq w\}\text{ and } B(w)^w\cong R_w.\]
\end{prop}
\begin{proof}
    For all $s\in S$ we define $c_s$ and $d_s$ as in \hyperref[lem:csdsbasis]{Lemma~\ref*{lem:csdsbasis}}. From \hyperref[lem:cidcsbasis]{Lemma~\ref*{lem:cidcsbasis}} and \hyperref[lem:csdsbasis]{Lemma~\ref*{lem:csdsbasis}}, we may calculate $B_s^s=R(\frac{1}{x_s}d_s)$, and specifically, $1\otimes_{R^s}1=\frac{1}{x_s}c_s+\frac{1}{x_s}d_s\in B_s$. Now for any $w\in W$ we may choose a reduced expression $\w=(s_1, s_2, \ldots, s_r)$ for $w$. We know from the structure of tensoring over $R$ in $\mathcal{C}$ that \[BS(\w)^w=R(\frac{1}{x_{s_1}}d_{s_1}\otimes_R \frac{1}{x_{s_2}}d_{s_2}\otimes_R\cdots \otimes_R \frac{1}{x_{s_r}}d_{s_r})\cong R_w\]
    has rank 1.
    By \hyperref[lem:existence]{Lemma~\ref*{lem:existence}} we can take a decomposition of $BS(\w)$ into indecomposables $M_1, M_2, \ldots, M_k$. The category induces
    \[BS(\w)^w=M_1^w\oplus M_2^w\oplus\cdots\oplus M_k^w,\]
    and we have idempotent $R$-linear maps $\pi_i: BS(\w)^w\rightarrow M_i^w\subseteq BS(\w)^w$ for $i\in\{1, \ldots, k\}$. Since $BS(\w)^w$ is a rank 1 left $R$-module and $R$ has only trivial idempotents, $BS(\w)^w$ can have only trivial idempotent endomorphisms. Without loss of generality, this means $\pi_1$ is the identity and $\pi_i$ is the zero map for $i\neq 1$. Thus we have an indecomposable object $M_1\in\sbimmult$ with $M_1^w=BS(\w)^w\cong R_w$. Furthermore, as $M_1$ is a direct summand of $BS(\w)$, \[\mathrm{supp}_W(M_1)\subseteq\mathrm{supp}_W(BS(\w))\subseteq\{x\in W\mid x\leq w\}, \]
    so $M_1$ such a desired object $B(w)$.
\end{proof} 
\begin{rem}
    From \hyperref[sec:krull-schmidt]{Section~\ref*{sec:krull-schmidt}}, we have two non-isomorphic objects $B_s$ and $N_\lambda$ for $\lambda\notin\{\pm1\}$ both with support $\{\id, s\}=\{x\in W\mid x\leq s\}$ and $B_s^s=N_{\lambda}^s\cong R_s$.
\end{rem}
\section{More on Morphisms}
\label{sec:morphisms}

In this section, we again work generally with \hyperref[assump:assump]{Assumption~\ref*{assump:assump}}. For clarity, in this section we will write $\cdot\underset{s}\vert\cdot$ for $\cdot\otimes_{R^s}\cdot$ and $\cdot\otimes \cdot$ for $\cdot\otimes_{R}\cdot$.
\begin{notn}
    For $\x=(s_1, s_2\ldots, s_\ell)\in S^\ell$ an expression for $x\in W$ and $e=(e_1, e_2, \ldots, e_\ell)\in\{0, 1\}^\ell$, we define $\x^e:= s_1^{e_1}s_2^{e_2}\ldots s_\ell^{e_\ell}\in W$. We define $u_{\x}:=1\underset{s_1}\vert 1\underset{s_2}\vert \cdots \underset{s_l}\vert 1\in BS(\x)$. For $k\in \{0, 1, \ldots, \ell\}$, define
\[\underline{x_{\leq k}}=(s_1,\ldots,s_k),\quad e_{\leq k}=(e_1,\ldots,e_k),
\quad w_k=\underline{x_{\leq k}^{e_{\leq k}}}, \quad \underline{x_{>k}}=(s_{k+1},\ldots, s_\ell).\]
\end{notn}
\begin{assum}
\label{assump:rex}
For any distinct $s, t\in S$ such that the order $m_{st}$ of $st$ is finite, there exists a morphism $BS(\x)\rightarrow BS(\y)$ in $\mathcal{C}$ sending $u_{\x}$ to $u_{\y}$, where $\x=(s, t, s, t, \ldots)\in S^{m_{st}}$ and $\y=(t, s, t, s, \ldots)\in S^{m_{st}}$.
\end{assum}
It is a fact of Coxeter groups (Matsumoto's theorem) that for any two reduced expressions $\x'$ and $\y'$ of the same word $w\in W$, $\x'$ and $\y'$ are related by a finite sequence of \textit{braid moves}, each of which replaces a consecutive subword $(s,t,s,t,...)$ of length $m_{st}$ by a subword $(t, s, t, s,...)$ of length $m_{st}$, where $s \neq t$ and $m_{st} < \infty$. By \hyperref[assump:rex]{Assumption~\ref*{assump:rex}}, each braid moves induces a morphism in $\mathcal C$, and composing them gives a morphism $BS(\x')\rightarrow BS(\y')$ in $\mathcal C$ sending $u_{\x'}\mapsto u_{\y'}$. This morphism may depend on the sequence of braid moves, so for each pair $(\x',\y')$ we fix one such sequence and denote the resulting morphism by $\mathrm{rex}$. 

In our case of $W=\asl_2$, there are no braid relations, and every word has a unique reduced expression. Therefore, \hyperref[assump:rex]{Assumption~\ref*{assump:rex}} is vacuously satisfied. From the assumption, we may construct for any expression $\x\in S^\ell$, $e\in\{0, 1\}^\ell$, and $k\in \{0, 1, \ldots, \ell\}$ a morphism in $\mathcal{C}$;
$LL_{\underline{x_{\leq k}}, e_{\leq k}}: BS({\underline{x_{\leq k}}})\longrightarrow BS({\underline{w_k}}) $
where we fix a reduced expression $\underline{w_k}$ for each $w_k$. These morphisms satisfy the following properties:
\begin{enumerate}
    \item  For $k\in\{0, \ldots, \ell\}$, $LL_{\x, e}$ factors as  
\[BS(\x)=BS(\underline{x_{\leq k}})\otimes BS(\underline{x_{>k}})\xrightarrow{LL_{\underline{x_{\leq k}}, e_{\leq k}} \otimes \Id_{BS(\underline{x_{>k}})}}BS(\underline{w_k})\otimes BS(\underline{x_{>k}})\rightarrow BS(\w)\]where $w=\underline{x^e}$. \item  $\{LL_{\x, e}\mid \x^e=\id\}$ is a left $R$-basis for $\text{Hom}_{\mathcal{C}}(BS(\underline{x}), R)$. 
\end{enumerate}
For the construction of these morphisms, called \textit{light leaves}, and the proofs of these properties, see \hyperref[sec:append]{Appendix}.
\begin{thm}
    For expressions $\w$ and $\x$, \[\text{Hom}_{\mathcal{C}}(BS(\w), BS(\x)\otimes B_s)\cong \text{Hom}_{\mathcal{C}}(BS(\w)\otimes B_s, BS(\x)).\]
\end{thm}
\begin{proof}
    We use the $\mathcal{C}$-morphism $\text{ev}_s: B_s\otimes B_s\rightarrow R$ as in \hyperref[notn:evs-coevs]{Notation~\ref*{notn:evs-coevs}} and $\text{coev}_s: R\rightarrow B_s\otimes B_s$ defined by $1\mapsto \frac{1}{2}(x_s\underset{s}\vert 1\underset{s}\vert 1 + 1\underset{s}\vert 1\underset{s}\vert x_s)$,
    another morphism in $\mathcal{C}$. This can be checked by verifying that $x_s\underset{s}\vert 1\underset{s}\vert1 + 1\underset{s}\vert1\underset{s}\vert x_s$ is indeed in $BS(\underline{ss})^e_Q= Q(c_s\otimes c_s)\oplus Q(d_s\otimes d_s)$, which implies that the map both respects the $Q$-decompositions and $(R, R)$-bimodule structure.
 Now we define the adjunction map
    $A: \text{Hom}_{\mathcal{C}}(BS(\w), BS(\x)\otimes B_s)\rightarrow  \text{Hom}_{\mathcal{C}}(BS(\w)\otimes B_s, BS(\x))$
    by \[A(F)=(\Id_{BS(\x)}\otimes\text{ev}_s)\circ (F\otimes\Id_{B_s}).\]
    Since $\Id_{BS(\x)}\in\text{Hom}_\mathcal{C}(BS(\x), BS(\x))$, $\text{ev}_s\in\text{Hom}_\mathcal{C}(BS(\underline{ss}), R)$, $F\in\text{Hom}_{\mathcal{C}}(BS(\w), BS(\x)\otimes B_s)$, and $\Id_{B_s}\in \text{Hom}_\mathcal{C}(B_s, B_s)$, we indeed get $A(F)\in\text{Hom}_{\mathcal{C}}(BS(\w)\otimes B_s, BS(\x))$.
    It now suffices to give an inverse map for $A$. Consider
    \[A^{-1}: \text{Hom}_{\mathcal{C}}(BS(\w)\otimes B_s, BS(\x))\rightarrow \text{Hom}_{\mathcal{C}}(BS(\w), BS(\x)\otimes B_s)\]
    defined by \[A^{-1}(G)=(G\otimes\Id_{B_s})\circ(\Id_{BS(\w)}\otimes\text{coev}_s).\]
    See \hyperref[sec:append]{Appendix} for the proof that $A$ and $A^{-1}$ are in fact inverses. We thus get \[\text{Hom}_{\mathcal{C}}(BS(\w), BS(\x)\otimes B_s)\cong \text{Hom}_{\mathcal{C}}(BS(\w)\otimes B_s, BS(\x)).\]
\end{proof}
For an expression $\x=(s_1, \cdots, s_\ell)\in S^\ell$, define $\underline{x_{\text{rev}}}:=(s_\ell, \cdots, s_1)$.
\begin{cor}
    \label{cor:hom-repeated-adjoint}
    $\text{Hom}_{\mathcal{C}}(BS(\w), BS(\x))\cong \text{Hom}_{\mathcal{C}}(BS(\w)\otimes BS(\underline{x_{\text{rev}}}), R).$
\end{cor}
\begin{proof}
    This is found by repeatedly applying the adjunction isomorphism.
\end{proof}
\begin{prop}
    \label{prop:bw-bx-maps}
    Consider any expression $\w\in S^l$. Under the adjunction \[A: \text{Hom}_{\mathcal{C}}(BS(\w), BS(\x)\otimes B_s)\xrightarrow{\;\;\sim\;\;}\text{Hom}_{\mathcal{C}}(BS(\w)\otimes B_s, BS(\x))\]
    we have that if $G \in \text{Hom}(BS(\w) \otimes B_s,BS(\x))$ is of the form \[G: BS(\w) \otimes B_s \xrightarrow{g \otimes \Id_{B_s}} BS(\v)\otimes B_s \xrightarrow{g'} BS(\underline{x})\] where $\underline{v}$ is a reduced expression for $v=\w^e$ for some $e\in \{0, 1\}^l$, then \[A^{-1}(G):BS(\w) \xrightarrow{g} BS(\underline{v}) \xrightarrow{A^{-1}(g')} BS(\x) \otimes B_s. \]
\end{prop}
\begin{proof}
    We have by definition
    \begin{align*}
        A^{-1}(g') &= (g '\otimes \Id_{B_s})\circ(\Id_{BS(\v)} \otimes \text{coev}_s),
    \end{align*}
    and thus \begin{align*}
        A^{-1}(G)&= A^{-1}(g' \circ( g \otimes \Id_{B_s}))\\&= 
        (g'\otimes \Id_{B_s}) \circ (g \otimes \Id_{B_s} \otimes \Id_{B_s}) \circ (\Id_{BS(\w)} \otimes \text{coev}_s) \\
        &=(g' \otimes \Id_{B_s}) \circ  (\Id_{BS(\v)} \otimes \text{coev}_s) \circ g \\
        &= A^{-1}(g')\circ g.
    \end{align*}
\end{proof}
\begin{thm}
    Take a reduced expression $\w=(s_1, s_2, \cdots, s_\ell)\in S^\ell$.
    Let $I$ be the ideal generated by 
    \begin{align*}
        \{ \varphi \in \text{End}_\mathcal{C}(BS(\w))\mid\text{ }&\varphi \text{ is of the form } BS(\underline{w}) \xrightarrow{a} BS(\underline{v}) \xrightarrow{b} BS(\underline{w})\\&\text{where } v<w \text{ and } a, b \text{ are morphisms in }\mathcal{C}\\&\text{and }\v\text{ is reduced}\}. 
    \end{align*}Then \[
    \text{End}_\mathcal{C}(BS(\w))/I \cong R
    \]
    as rings. In particular, modulo $I$, $\text{End}(BS(\underline{w}))$ has no nontrivial idempotents, since $R$ has none.
\end{thm}
\begin{proof}
    We consider the ring homomorphism \[\chi: \text{End}_\mathcal{C}(BS(\w))\rightarrow \text{End}_R(BS(\w)^w)\cong R,\]
    where the isomorphism follows from $BS(\w)^w\cong R_w$. This is a surjection, since left multiplication by $r\in R$ is an endomorphism of $BS(\w)$ in $\mathcal{C}$ that restricts to multiplication by $r$ on $BS(\w)^w$. Since $BS(\v)$ has no $w$-component for $v<w$ and $\v$ reduced, every morphism in $I$ is the zero map on $BS(\w)^w$, and thus $I\subseteq\text{ker }\chi$. It remains to show that $\text{ker }\chi\subseteq I$.
    
    From \hyperref[cor:hom-repeated-adjoint]{Corollary~\ref*{cor:hom-repeated-adjoint}}, \[\text{Hom}_{\mathcal{C}}(BS(\w), BS(\w))\cong \text{Hom}_{\mathcal{C}}(BS(\w)\otimes_R BS(\underline{w_{\text{rev}}}), R),\]
    and by the second property of light leaves we know latter has left $R$-basis $\{LL_{\w\underline{w_{\text{rev}}},ef }\mid \w^e\underline{w_{\text{rev}}}^f=\id\}$ where $e, f\in \{0, 1\}^\ell$. Thus $\text{End}_{\mathcal{C}}(BS(\w))$ has left $R$-basis $\{(A^{-1})^{\circ \ell}(LL_{\w\underline{w_{\text{rev}}}, ef})\mid \w^e\underline{w_{\text{rev}}}^f=\id\}$.
    The first property of light leaves says
    \[LL_{\w\underline{w_{\text{rev}}}, ef} = g' \circ (LL_{\w, e} \otimes \Id_{B_{\underline{w_{\text{rev}}}}}) = g' \circ (LL_{\w, e} \otimes \Id_{B_{\underline{w_{\text{rev},\leq l-1}}}} \otimes \Id_{B_{s_1}}).\]
    By \hyperref[prop:bw-bx-maps]{Proposition~\ref*{prop:bw-bx-maps}}, 
    \[A^{-1}(LL_{\w\underline{w_{\text{rev}}}, ef}) = A^{-1}(g') \circ (LL_{\w, e} \otimes \Id_{B_{\underline{w}_{rev,\leq l-1}}}),\]
    and repeatedly applying $A^{-1}$,
    \[(A^{-1})^{\circ \ell}(LL_{\w\underline{w_{\text{rev}}}, ef})=(A^{-1})^{\circ l}(g')\circ LL_{\w, e},\]
    which factors through $BS(\v)$, where $\v$ is the chosen reduced expression for $\w^e$.
    Since $\w$ is reduced, for all $e\neq (1, \ldots, 1)$, we get $v< w$, so $(A^{-1})^{\circ \ell}(LL_{\w\underline{w_{\text{rev}}}, ef})\in I$. In the case where $e=(1, \ldots, 1)$, again $\w$ being reduced means $\w^e\underline{w_{\text{rev}}}^f=\id$ forces $f=(1, \ldots, 1)$. Therefore every element of $\text{End}_{\mathcal{C}}(BS(\w))$ has the form $rb+i$ for some $r\in R$, $i\in I$, where $b=(A^{-1})^{\circ \ell}(LL_{\w\underline{w_{\text{rev}}}, ef})$ for $e=f=(1, \ldots, 1)$.
    
    Now let $a=\chi(b)$. Surjectivity of $\chi$ means that for some $r\in R$, $i\in I$, \[ra=\chi(rb)=\chi(rb+i)=1.\]
    Thus $a$ is a unit in $R$. Then, \[\chi(rb+i)=0\implies ra=0\implies r=0\implies rb+i\in I,\]
    so $\text{ker }\chi\subseteq I$ indeed.
\end{proof}
\begin{cor}
    For any $w\in W$ with an reduced expression $\w$, consider any decomposition of $BS(\w)$ into $k$ indecomposables $M_1\oplus M_2\oplus \cdots\oplus M_k$. Then, exactly one of these $k$ indecomposables has a nonzero $w$-twisted component, and all the other indecomposables have zero $w$-twisted component and are direct summands of $\bigoplus\limits_{v<w}BS(\v)^{\oplus n_v}$ for some multiplicities $n_v\in\mathbb N$.
\end{cor}
\begin{proof}
    Given such a decomposition, we have the idempotent projection maps $\pi_i: BS(\w)\rightarrow M_i\subseteq BS(\w)$ in $\text{End}_{\mathcal{C}}(BS(\w))$ for all $i\in\{1, \ldots, k\}$, and
    \[\Id_{BS(\w)}=\pi_1+\pi_2+\ldots+\pi_k.\]
    Since the only idempotents of $\text{End}_{\mathcal{C}}(BS(\w))/I$ are 0 and the identity, without loss of generality $\pi_1$ is the identity in $\text{End}_{\mathcal{C}}(BS(\w))/I$ and $\pi_i\in I$ for all $i>1$. Therefore, for all $i>1$, $\pi_i$ factors through $\bigoplus\limits_{v<w}BS(\v)^{\oplus n_v}$ for some multiplicities $n_v\in\mathbb N$. We write
    \[\pi_i: BS(\w)\xrightarrow{a}\bigoplus\limits_{v<w}BS(\v)^{\oplus n_v}\xrightarrow{b}BS(\w).\]
    Notably, $w\notin\mathrm{supp}_W\big(\bigoplus\limits_{v<w}BS(\v)^{\oplus n_v}\big)$, so $\text{im}(\pi_i)=M_i$ has zero $w$-twisted component for $i>1$. Since 
    \[BS(\w)^w=M_1^w\oplus M_2^w\oplus\cdots\oplus M_k^w\]
    and $BS(\w)^w\cong R_w$ is nonzero, $M_1$ must have nonzero $w$-twisted component. It remains to show that each $M_i$ for $i>1$ is in fact a direct summand of $\bigoplus\limits_{v<w}BS(\v)^{\oplus n_v}$. To do so, define $u:=a\vert_{M_i}: M_i\rightarrow \bigoplus\limits_{v<w}BS(\v)^{\oplus n_v}$ and $v:=\pi_i\circ b: \bigoplus\limits_{v<w}BS(\v)^{\oplus n_v}\rightarrow M_i$. We have
    \[vu=\pi_i\circ b\circ a\vert_{M_i}=\pi_i^2\vert_{M_i}=\id_{M_i},\]
    so indeed, $M_i$ is a direct summand of $\bigoplus\limits_{v<w}BS(\v)^{\oplus n_v}$.
    \end{proof}

\subsection*{Acknowledgments} This research was conducted as part of MIT's 2026 Summer Undergraduate Research Program (SPUR). It is a pleasure to thank our mentor, Julia Meng, for  guidance on the direction of the project, support through the program, and help in editing the paper.
We are grateful to Roman Bezrukavnikov for proposing the project. We thank David Jerison and Jonathan Bloom for their advice during the weekly meetings and for organizing the program. 

\bibliography{biblio}{}

@BOOK{IntroToSBim,
  title     = "Introduction to Soergel bimodules",
  author    = "{Ben Elias; Shotaro Makisumi; Ulrich Thiel; Geordie Williamson}",
  DOI = {10.1007/978-3-030-48826-0},
  publisher = "Springer Nature",
  month     =  sep,
  year      =  2020,
  address   = "Cham, Switzerland",
  language  = "en",
}

@article{Abe_2021, title={A bimodule description of the Hecke category}, volume={157}, DOI={10.1112/S0010437X21007466}, note = {\href{https://arxiv.org/abs/1901.02336v3}{arXiv:1901.02336v3}}, number={10}, journal={Compositio Mathematica}, author={Abe, Noriyuki}, year={2021}, pages={2133–2159}}

@article{elias2014hodge,
  author  = {Elias, Ben and Williamson, Geordie},
  title   = {The {H}odge theory of {S}oergel bimodules},
  journal = {Annals of Mathematics},
  volume  = {180},
  DOI = {10.4007/annals.2014.180.3.6},
  number  = {3},
  pages   = {1089--1136},
  year    = {2014}
}
\bibliographystyle{plainurl}

\newpage

\section{Appendix}\label{sec:append}
\subsection{Decomposition Proofs}
\newtheoremstyle{manualprop}
  {\topsep}   
  {\topsep}   
  {\itshape}  
  {}          
  {\bfseries} 
  {.}         
  { }         
  {\thmname{#1}\thmnumber{ #2}\thmnote{ #3}}
\theoremstyle{manualprop}
\newtheorem*{proposition*}{Proposition}
\begin{proposition*}[3.17]
    For $l=2$, $BS(sts)$ is indecomposable.
\end{proposition*}\begin{proof}
     It suffices to show that $BS(sts)$ has no nontrivial idempotent endomorphisms. Let $\pi\in\text{End}_{\mathcal{C}}(BS(sts))$ be an idempotent endomorphism. Then $\pi\otimes_{R}\Id_Q$ must induce idempotent endomorphisms on $BS(sts)^w_Q$ for every $w\in W$. From \hyperref[lem:csdsbasis]{Lemma~\ref*{lem:csdsbasis}} and the structure of tensor products over $R$ in $\mathcal{C}$, we have
     \begin{align*}
         &BS(sts)^{\id}_Q=Qc_sc_tc_s\oplus Qd_sc_td_s\\
         &BS(sts)^{s}_Q=Qc_sc_td_s\oplus Qd_sc_tc_s\\
         &BS(sts)^{t}_Q=Qc_sd_tc_s\\
         &BS(sts)^{sts}_Q=Qd_sd_td_s\\
         &BS(sts)^{ts}_Q=Qc_sd_td_s\\
         &BS(sts)^{st}_Q=Qd_sd_tc_s.
     \end{align*}
     (The $\otimes_R$ here has been omitted and is implicit.) Therefore, $\pi$ is determined by \[A:=\begin{bmatrix}
         a_{11} & a_{12}\\
         a_{21} & a_{22}
     \end{bmatrix},\text{ }B:=\begin{bmatrix}
         b_{11} & b_{12}\\
         b_{21} & b_{22}
     \end{bmatrix} \in \text{Mat}_{2\times2}(Q)\text{ and } j_t, j_{sts}, j_{ts}, j_{st}\in Q\]
     where
     \begin{align*}
         &\pi(c_sc_tc_s)=a_{11}c_sc_tc_s+a_{12}d_sc_td_s\\
         &\pi(d_sc_td_s)=a_{21}c_sc_tc_s+a_{22}d_sc_td_s\\
         &\pi(c_sc_td_s)=b_{11}c_sc_td_s+b_{12}d_sc_tc_s\\
         &\pi(d_sc_tc_s)=b_{21}c_sc_td_s+b_{22}d_sc_tc_s\\
         &\pi(c_sd_tc_s)=j_tc_sd_tc_s\\
         &\pi(d_sd_td_s)=j_{sts}d_sd_td_s\\
         &\pi(c_sd_td_s)=j_{ts}c_sd_td_s\\
         &\pi(d_sd_tc_s)=j_{st}d_sd_tc_s.
     \end{align*}
     Since $\pi$ is idempotent, we know that $j_t, j_{sts}, j_{ts}, j_{st}\in\{0, 1\}$, and $A$ and $B$ are idempotent. We know from \hyperref[lem:cidcsbasis]{Lemma~\ref*{lem:cidcsbasis}} that $BS(sts)$ has \[\{c_{\id}c_{\id}c_{\id}, c_\id c_\id c_s, c_\id c_tc_\id, c_\id c_tc_s, c_sc_\id c_\id, c_s c_\id c_s, c_sc_tc_\id, c_sc_tc_s\}\]as a left $R$-basis. We can write every element of our canonical $Q$-basis for $BS(sts)\otimes_R Q$ in terms of our $R$-basis for $BS(sts)$. For example,
         \begin{align*}
             d_sd_tc_s&=(x_sc_\id-c_s)(x_tc_\id-c_t)c_s\\
             &=(x_sc_\id-c_s)(x_tc_\id c_s-c_tc_s)\\
             &=x_s(c_\id x_t)c_\id c_s-x_sc_\id c_tc_s-(c_s x_t)c_\id c_s+c_sc_tc_s\\
             &=x_s(s(x_t)c_\id +\partial_s(x_t)c_s)c_\id c_s - x_sc_\id c_tc_s-x_tc_sc_\id c_s + c_sc_tc_s\\
             &=x_sx_tc_\id c_\id c_s - x_sc_\id c_tc_s-x_tc_sc_\id c_s + c_sc_tc_s
         \end{align*}
         since $s(x_t)=x_t$ in the $l=2$ case. The table below summarizes this change of basis, with empty spaces denoting zero coefficients. {\par\centering\begin{tabular}{|l|c|c|c|c|c|c|c|c|}
    \hline
     & $c_\id c_\id c_\id$ & $c_\id c_\id c_s$ & $c_\id c_t c_\id$ & $c_\id c_t c_s$ & $c_s c_\id c_\id$ & $c_s c_\id c_s$ & $c_s c_t c_\id$ & $c_s c_t c_s$ \\ \hline
    $c_sc_tc_s=$ &  &  &  &  &  &  &  & 1 \\ \hline
    $d_sc_td_s=$ &  &  & $-x_s^2$ & $-x_s$ &  &  & $x_s$ & 1 \\ \hline
    $c_sc_td_s=$ &  &  &  &  &  &  & $x_s$ & -1 \\ \hline
    $d_sc_tc_s=$ &  &  &  & $x_s$ &  &  &  & -1 \\ \hline
    $c_sd_tc_s=$ &  &  &  &  &  & $x_t$ &  & -1 \\ \hline
    $d_sd_td_s=$ & $-x_s^2x_t$ & $-x_sx_t$ & $x_s^2$ & $x_s$ & $x_sx_t$ & $x_t$ & $-x_s$ & -1 \\ \hline
    $c_sd_td_s=$ &  &  &  &  & $x_sx_t$ & $-x_t$ & $-x_s$ & 1 \\ \hline
    $d_sd_tc_s=$ &  & $x_sx_t$ &  & $-x_s$ &  & $-x_t$ &  & 1 \\ \hline
  \end{tabular}\par}
Using this, we do a change of basis to compute $\pi(c_\id c_\id c_\id)$ in terms of the left $R$-basis.
{\par\renewcommand{\arraystretch}{1.3}\centering\begin{tabular}{c|c}
$R$-basis element & coefficient in $R$\\ \hline
$c_\id c_\id c_\id$ & $j_{sts}$\\ \hline
$c_\id c_\id c_s$ & $\frac{j_{sts}-j_{st}}{x_s}$ \\ \hline
$c_\id c_t c_\id$ & $\frac{-(a_{12}-a_{22})-j_{sts}}{x_t}$ \\ \hline
$c_\id c_t c_s$ & $\frac{-(a_{12}-a_{22})+(b_{12}-b_{22})-j_{sts}+j_{st}}{x_sx_t}$ \\ \hline
$c_s c_\id c_\id$ & $\frac{-j_{sts}+j_{ts}}{x_s}$\\ \hline
$c_s c_\id c_s$ & $\frac{j_t-j_{sts}-j_{ts}+j_{st}}{x_s^2}$ \\ \hline
$c_s c_t c_\id$ & $\frac{(a_{12}-a_{22})+(b_{11}-b_{21})+j_{sts}-j_{ts}}{x_sx_t}$ \\ \hline
$c_s c_t c_s$ & $\frac{(a_{11}-a_{21})+(a_{12}-a_{22})-(b_{11}-b_{21})-(b_{12}-b_{22})-j_t+j_{sts}+j_{ts}-j_{st}}{x_s^2x_t}$ \\ 
\end{tabular}\par}
Specifically, the coefficients of $c_\id c_\id c_s$, $c_s c_\id c_\id$, and $c_sc_\id c_s$ show that $x_s$ must divide the pairwise differences of $j_t, j_{sts}, j_{ts}, j_{st}\in\{0, 1\}$. As $x_s$ is not a unit in $R$, we must have that $j_t=j_{sts}=j_{ts}=j_{st}$. Without loss of generality, we take these all to be $0$ (otherwise we'd use the idempotent endomorphism $\Id_{BS(sts)}-\pi$). Substituting in the $j$'s for $\pi(c_\id c_\id c_\id)$ and computing $\pi(c_\id c_\id c_s)$ (the middle column below) and $\pi(c_s c_\id c_\id)$ (the rightmost column below) in terms of the $R$-basis gives the table below, with empty spaces representing zeroes.
{\par\centering\renewcommand{\arraystretch}{1.3}\begin{tabular}{c|c|c}
$R$-basis element & coefficient in $R$ for $\pi(c_\id c_\id c_s)$ & coefficient in $R$ for $\pi(c_s c_\id c_\id)$\\ \hline
$c_\id c_\id c_\id $ & & \\ \hline
$c_\id c_\id c_s $ & & \\ \hline
$c_\id c_t c_\id $ & $\frac{-a_{12}x_s}{x_t}$ & $\frac{-a_{12}x_s}{x_t}$\\ \hline
$c_\id c_t c_s $ & $\frac{-a_{12}+b_{22}}{x_t}$& $\frac{-a_{12}+b_{12}}{x_t}$\\ \hline
$c_s c_\id c_\id $ & & \\ \hline
$c_s c_\id c_s $ & & \\ \hline
$c_s c_t c_\id $ & $\frac{a_{12}+b_{21}}{x_t}$& $\frac{a_{12}+b_{11}}{x_t}$\\ \hline
$c_s c_t c_s $ & $\frac{a_{11}+a_{12}-b_{21}-b_{22}}{x_sx_t}$ & $\frac{a_{11}+a_{12}-b_{11}-b_{12}}{x_sx_t}$\\
\end{tabular}\par}
From this, we can conclude that $\frac{x_s}{x_t}A, \frac{x_s}{x_t}B\in\text{Mat}_{2\times 2}(R)$. Observe that neither $a_{11}+a_{22}$ nor $b_{11}+b_{22}$ can be 1, since $\frac{x_s}{x_t}\not\in R$. Thus, $a_{12}=a_{21}=b_{12}=b_{21}=0$, as $R$ is a domain. So $a_{11}, a_{22}, b_{11}, b_{22}$ are idempotents in $Q$, and therefore are in $\{0, 1\}$. Once again, $\frac{x_s}{x_t}\not\in R$, so these must all be 0. Therefore, $\pi$ is the zero map. Thus the only idempotent endomorphisms of $BS(sts)$ when $l=2$ are trivial. So $BS(sts)$ is indecomposable.
\end{proof}
\begin{proposition*}[3.18]
    For $l=3$, $BS(sts)$ is decomposable. Specifically, $BS(sts)\cong B_s\oplus (R\otimes_{R^{s, t}}R)$, where $R^{s, t}$ denotes the subring of elements of $R$ that are both $s$-invariant and $t$-invariant.
\end{proposition*}
\begin{proof}
    For clarity, we write $\cdot\underset{s}\vert\cdot$ for $\cdot\otimes_{R^s}\cdot$, $\cdot\underset{t}\vert\cdot$ for $\cdot\otimes_{R^t}\cdot$, and $\cdot\otimes \cdot$ for $\cdot\otimes_{R}\cdot$.
    Consider the map $i: B_s\rightarrow BS(sts)$ with $i(a\underset{s}\vert d)=a\underset{s}\vert zc_t\underset{s}\vert d.$
    This respects the $R$-bimodule structure. For $w, w'\in \mathrm{supp}(BS(sts))=\{\id, s, t, st, ts, sts\}$, $w$ and $w'$ act in the same way on $R$ iff $w=w'$. Together, this is enough to conclude that $i$ respects the $Q$-decomposition. Therefore $i$ is an morphism in $\mathcal{C}$. Now consider the map $i': BS(sts)\rightarrow B_s$ with $i'(a\underset{s}\vert b\underset{t}\vert c\underset{s}\vert d)=-\zeta\partial_s(z^{-1}bc)a\underset{s}\vert d$. We can similarly check that $i'$ is a morphism in $\mathcal{C}$. Moreover, for $a\underset{s}\vert d\in B_s$, 
    \begin{align*}
        i'i(a\underset{s}\vert d)&=i'(a\underset{s}\vert zc_t\underset{s}\vert d)\\
        &=-\zeta\partial_s(x_t)a\underset{s}\vert d\\
        &=-\zeta(1+\zeta)a\underset{s}\vert d\\
        &=a\underset{s}\vert d
    \end{align*}
    as $\zeta^2+\zeta+1=0$, so $i'i=\Id_{B_s}$. Therefore, $B_s$ is a direct summand of $BS(sts)$.
    
    We now compute the complement summand. Consider the idempotent $f:=1-ii'\in\text{End}_{\mathcal C}(BS(sts))$. Specifically, \[f(a\underset{s}\vert b\underset{t}\vert c\underset{s}\vert d)=a\underset{s}\vert (b\underset{t}\vert c+\zeta\partial_s(z^{-1}bc)zc_t)\underset{s}\vert d.\]
    It remains to show that $\text{im}(f)\cong R\otimes_{R^{s, t}}R$. We consider the $R$-bimodule homomorphism $\Phi: R\otimes_{R^{s, t}}R\rightarrow \text{im}(f)$
    where \[\Phi(a\otimes_{R^{s, t}}d)=a\underset{s}\vert z\underset{t}\vert1\underset{s}\vert d=f(a\underset{s}\vert z\underset{t}\vert1\underset{s}\vert d)\in\text{im}(f).\]
    Specifically, $\Phi=\Id_R\underset{s}\vert\phi\underset{s}\vert\Id_R$ where $\phi: R^s\otimes_{R^{s, t}}R^s\rightarrow \text{im}(f_t)$ where $f_t$ is the map $B_t\rightarrow B_t$ sending $b\underset{t}\vert c\mapsto b\underset{t}\vert c+\zeta\partial_s(z^{-1}bc)zc_t$. (Note that $f_t$ is not a $(R, R)$-bimodule homomorphism, but it is a $(R_s, R_s)$ homomorphism, which is enough.) Explicitly, for $b, c\in R^{s},$ \begin{align*}
        a\underset{s}\vert \phi(b\otimes_{R^{s, t}}c)\underset{s}\vert d&=\Phi(a\underset{s}\vert b\otimes _{R^{s, t}} c\underset{s}\vert d)\\&=\Phi(ab\otimes _{R^{s, t}} cd)\\
        &=ab\underset{s}\vert z\underset{t}\vert1\underset{s}\vert cd\\
        &=a\underset{s}\vert bz\underset{t}\vert c\underset{s}\vert d,
    \end{align*}
    so $\phi(b\otimes_{R^{s, t}}c)=bz\underset{t}\vert c\in \text{im}(f_t).$
    Since $R=R^s\oplus x_sR^s$ is free over $R^s$, it is flat over $R^s$, and so to show that $\Phi$ is an isomorphism, it suffices to show that $\phi$ is an isomorphism.
    
    To do this, observe that $R=R^s\oplus zR^s$. Therefore, $B_t$ has \[\{1\underset{t}\vert 1, \quad1\underset{t}\vert z, \quad z\underset{t}\vert 1, \quad z\underset{t}\vert z\}\]
    as a left $R^s$-basis. We compute
    \[f_t(1\underset{t}\vert 1)=-\zeta(z\underset{t}\vert z+1\underset{t}\vert 1), \quad f_t(1\underset{t}\vert z)=1\underset{t}\vert z, \quad f_t(z\underset{t}\vert 1)=z\underset{t}\vert1, \quad f_t(z\underset{t}\vert z)=-\zeta^2(z \underset{t}\vert z + 1\underset{t}\vert 1),\]
    and so $\text{im}(f_t)$ has 
    \[\{p_0:= z\underset{t}\vert z+1\underset{t}\vert 1, \quad p_1:=z\underset{t}\vert 1, \quad p_2:=1\underset{t}\vert z\}\]as a left $R^s$-basis. We compute $R^{s, t}=\mathbb C[z^3+z^{-3}]=\mathbb C[u^3-3u]$ and $R^s=\mathbb C[u]$ where $u=z+z^{-1}$. Therefore, $R^s$ has $\{1, u, u^2\}$ as an $R^{s, t}$-basis. Hence \[\{b_0:=1\otimes_{R^{s, t}}1, \quad b_1:=1\otimes_{R^{s, t}}u, \quad b_2:=1\otimes_{R^{s, t}}u^2\}\]
    form a left $R^s$-basis for $R^s\otimes_{R^{s, t}}R^s$. We compute
    \begin{align*}
        \phi(b_0)&=p_1\\
        \phi(b_1)&=(1-\zeta^{-1})p_0+\zeta^{-1}up_1\\
        \phi(b_2)&=(1-\zeta)up_0+\zeta(u^2-3)p_1+3\zeta p_2,
    \end{align*}
    and so $\phi$ can be seen as the matrix 
    \[\begin{bmatrix}
        0 & 1-\zeta^{-1} & (1-\zeta)u\\
        1 & \zeta^{-1}u & \zeta(u^2-3)\\
        0 & 0 & 3\zeta
    \end{bmatrix}\]
    with respect to these left bases. This matrix has determinant $3(1-\zeta)\in\mathbb C\setminus\{0\},$ and therefore is invertible in $\text{Mat}_{3\times 3}(R^s)$. Thus $\phi$ is an isomorphism of $(R^s, R^s)$-bimodules, making $\Phi$ an isomorphism of $(R, R)$-bimodules. Therefore, we can define for $w\in W$ $(R\otimes_{R^{s, t}}R)^w_Q$ as the preimage of $(\text{im}(f))^w_Q$ of in $(R\otimes_{R^{s, t}}R)\otimes_R Q$, making $\Phi$ an isomorphism in $\mathcal{C}$. Therefore, $R\otimes_{R^{s, t}} R\cong \text{im}(f)$ in $\mathcal{C}$. Thus $BS(sts)$ decomposes as $B_s\oplus (R\otimes_{R^{s, t}} R)$.
    
    Finally, we know $B_s$ is indecomposable (\hyperref[prop:indecomp]{Proposition~\ref*{prop:indecomp}}). Moreover, since \begin{align*}
        BS(sts)\otimes Q&=Q_{\id}^2+Q_s^2+Q_{t}+Q_{sts}+Q_{ts}+Q_{st}\\
        B_s \otimes Q&=Q_{\id}+Q_s,
    \end{align*}
    we know that the support of $R\otimes_{R^{s, t}} R$ must be $\{\id, s, t, sts, ts, st\}$. Using \hyperref[observation:connect]{Observation~\ref*{observation:connect}}, this support is connected. And $R\otimes_{R^{s, t}} R$ is cyclic, so by \hyperref[lem:cyclic]{Lemma~\ref*{lem:cyclic}}, it is indecomposable.
\end{proof}
\begin{prop}
    \label{prop:nlambda}
    The object $N_\lambda:= \{(h, j)\in R_\id\oplus R_s\mid h(1)=j(1), h(-1)=\lambda j(-1)\}$ is indecomposable for all $\lambda\in\mathbb C^\times $.
\end{prop}
\begin{proof}
    Observe that $(x_s, 0)\in N_{\lambda}$ is $\id$-twisted and $(0, x_s)\in N_{\lambda}$ is $s$-twisted, so $N_{\lambda}$ has $Q$-decomposition
    \[N_{\lambda}\otimes_R Q=Q(x_s, 0)+Q(0, x_s).\]
    Now let $e$ be an idempotent endomorphism of $N_{\lambda}$; we want to show $e$ is trivial. Since \[e: Q(x_s, 0)\rightarrow Q(x_s, 0), \quad Q(0, x_s)\rightarrow Q(0, x_s),\]
    we know $e\big((x_s, 0)\big)=a(x_s, 0), e\big((0, x_s)\big)=b(0, x_s),$ for $a, b\in\{0, 1\}$. Now consider $(h_{\lambda}, 1)\in N_{\lambda}$ where \[h_{\lambda}:=\lambda(\frac{1-z}{2})+\frac{1+z}{2}.\]
    We have \[x_s(h_{\lambda}, 1)=h_{\lambda}(x_s, 0)+(0, x_s),\]
    so $e(h_{\lambda}, 1)=(h_{\lambda}a, b)$. For this to be in $N_{\lambda}$, we must have
    \[b(1)=(h_{\lambda}a)(1)=h_{\lambda}(1)a(1)=a(1),\]
    so $a=b$. Therefore $e$ is trivial.
\end{proof}
\subsection{Light Leaves}
We follow the presentation in Abe's paper \cite{Abe_2021} and verify that their results on the light leaves basis still hold in the multiplicative case. We continue to use assumption \hyperref[assump:assump]{Assumption~\ref*{assump:assump}}.
\begin{notn}
    \label{notn:evs-coevs}
    First, for $s\in S$, we have the following maps
    \begin{align*}
        \text{end}_s&:B_s\rightarrow R&&a\underset{s}\vert b\mapsto ab\\
        \text{merge}_s&: B_s\otimes B_s\rightarrow B_s &&a\underset{s}\vert b\underset{s}\vert c\mapsto a\partial_s(b)\underset{s}\vert c\\
        \text{ev}_s&: B_s\otimes B_s\rightarrow R &&a\underset{s}\vert b\underset{s}\vert c\mapsto a\partial_s(b)c
    \end{align*}
    where again $\partial_s(r)=\frac{r-s(r)}{x_s}$ makes these well-defined morphisms in $\mathcal{C}$ as $\partial_s: R\rightarrow R^s$.
\end{notn}
\begin{con}[Abe's light leaves]\label{cons:ll} Let $\x=(s_1,\ldots,s_\ell)\in S^\ell$, $e=(e_1,\ldots,e_\ell)\in\{0,1\}^\ell$. Then we define a \textit{light leaf} $LL_{\x,e}$, which is a morphism from $BS(\x)$ to $BS(\w)$ in $\mathcal{C}$, where $\w$ is a fixed reduced expression of $w=\x^e$.

For $k\in \{0, 1, \ldots, \ell\}$, define
\[\underline{x_{\leq k}}=(s_1,\ldots,s_k),\quad e_{\leq k}=(e_1,\ldots,e_k),
\quad w_k=\underline{x_{\leq k}^{e_{\leq k}}}.\]
We fix a reduced expression $\underline{w_k}$ of $w_k$ and define
\[ LL_{\underline{x_{\leq k}}, e_{\leq k}}:BS({\underline{x_{\leq k}}})\longrightarrow BS({\underline{w_k}}) \]
inductively as follows, with $<$ denoting the Bruhat order:
\begin{itemize}
    \item[(U0)] $e_k=0$ and $w_{k-1}s_k>w_{k-1}$
    \begin{align*}
        BS(\underline{x_{\leq k}})=BS(\underline{x_{\leq k-1}})\otimes B_{s_k}
        \xrightarrow{LL_{\underline{x_{\leq k-1}}, e_{\leq k-1}}\otimes\text{Id}_{B_{s_k}}}&\text{ }BS(\underline{w_{k-1}})\otimes B_{s_k}\\
        \xrightarrow{\text{Id}_{\underline{B_{w_{k-1}}}}\otimes \text{end}_{s_k}}&\text{ }BS(\underline{w_{k-1}})\otimes R=BS(\underline{w_{k}}),
    \end{align*}
    \item[(U1)] $e_k=1$ and $w_{k-1}s_k>w_{k-1}$   
    \begin{align*}
        BS(\underline{x_{\leq k}})=BS(\underline{x_{\leq k-1}})\otimes B_{s_k}
        \xrightarrow{LL_{\underline{x_{\leq k-1}}, e_{\leq k-1}}\otimes\text{Id}_{B_{s_k}}} &\text{ }BS(\underline{w_{k-1}})\otimes B_{s_k}\\
        \xrightarrow{\text{rex}}&\text{ }BS(\underline{w_k}),
    \end{align*}
    \item[(D0)] $e_k=0$ and $w_{k-1}s_k<w_{k-1}$\\
    Let $(t_1,\ldots,t_{p-1},s_k)$ be a reduced expression of $w_{k-1}$ ending with $s_k$. (It is a property of Coxeter groups that such a reduced expression exists.)
    \begin{align*}
        BS(\underline{x_{\leq k}})=BS(\underline{x_{\leq k-1}})\otimes B_{s_k}\xrightarrow{LL_{\underline{x_{\leq k-1}}, e_{\leq k-1}}\otimes\text{Id}_{B_{s_k}}}&\text{ }BS(\underline{w_{k-1}})\otimes B_{s_k}\\\xrightarrow{\text{rex}\otimes\text{Id}_{B_{s_k}}}&\text{ }BS(t_1\cdots t_{p-1}s_k)\otimes B_{s_k}\\
        \xrightarrow{\text{Id}_{BS(t_1\cdots t_{p-1})}\otimes \text{merge}_{s_k}}&\text{ }BS(t_1\cdots t_{p-1}s_k)\\\xrightarrow{\text{rex}}&\text{ }BS(\underline{w_k}),
    \end{align*}
    \item[(D1)] $e_k=1$ and $w_{k-1}s_k<w_{k-1}$\\
    Again, take $(t_1,\ldots,t_{p-1},s_k)$ a reduced expression of $w_{k-1}$ ending with $s_k$.
    \begin{align*}
        BS(\underline{x_{\leq k}})=BS(\underline{x_{\leq k-1}})\otimes B_{s_k}\xrightarrow{LL_{\underline{x_{\leq k-1}}, e_{\leq k-1}}\otimes\text{Id}_{B_{s_k}}}&\text{ }BS(\underline{w_{k-1}})\otimes B_{s_k}\\\xrightarrow{\text{rex}\otimes\text{Id}_{B_{s_k}}}&\text{ }BS(t_1\cdots t_{p-1}s_k))\otimes B_{s_k}\\\xrightarrow{\text{Id}_{BS(t_1\cdots t_{p-1})}
    \otimes \text{ev}_{s_k}}&\text{ }BS(t_1\cdots t_{p-1})\\\xrightarrow{\text{rex}}
    &\text{ }BS(\underline{w_k}).
    \end{align*}
\end{itemize}
The base case is $LL_{\underline{x_{\leq0}}, e_{\leq 0}}=\Id_R: R\rightarrow R$. By construction, the first property of light leaves holds. The proof of the second property is more involved, and we begin by introducing more notation.
\end{con}
\begin{notn}
    Fix an expression $\x\in S^\ell$. For $e\in\{0, 1\}^\ell$, we assign a label to $e$ at each index $i\in\{1, \ldots, \ell\}$ by assigning U to index $i$ if $\underline{x_{\leq i-1}}^{e_{\leq i-1}}s_i>\underline{x_{\leq i-1}}^{e_{\leq i-1}}$
    and D otherwise.
    
    Now fix a word $w\in W$. We define an ordering on $\prec=<_{\x, w}$ on $\{e\in \{0, 1\}^\ell\mid \x^e=w\}$ such that $f<e$ iff there exists an index $i\in\{1, \ldots \ell\}$ such that
    \begin{itemize}
        \item the labels of $e$ and $f$ are the same at any $j\in\{1, \ldots, i-1\},$
        \item and the label of $e$ is $D$ at $i$,
        \item and the label of $f$ is $U$ at $i$.
    \end{itemize}
    Abe proves in \cite[Lemma 3.9]{Abe_2021} that $\prec$ is a total-ordering. This is a property of Coxeter groups and has nothing to do with $R$, so we use it directly.
\end{notn}
\vspace{-0.5cm}

For $e\in \{0, 1\}^\ell$, we define $b_{\x,e}\in BS(\x)$ by $b_{\x, e}=b_1\otimes_{R}b_2\otimes_{R}\cdots\otimes_{R}b_l$ where $b_i\in B_{s_i}$ is defined by 
\[b_i=\begin{cases}
    1\underset{s_i}\vert 1 & \text{the label of $e$ at $i$ is $U$,}\\
    \frac{1}{2}x_{s_i}\underset{s_i}\vert 1 & \text{the label of $e$ at $i$ is $D$.}
\end{cases}\]
\begin{prop}[Abe's Proposition 3.10 in \cite{Abe_2021}] 
    \label{prop:LLmaps}
    Let $w \in W$ and $e,f \in \{0,1\}^\ell$ such that $\x^e=\x^f=w$. Fix a reduced expression $\w$ of $w$. Then we have
\[LL_{\underline{x},e}(b_{\underline{x},f})=\begin{cases}u_{\underline{w}} & f=e,\\0 & f\prec e.\end{cases} \]
\end{prop}
\begin{proof}
    We use the notation of $\underline{x_{\leq k}}$, $e_{\leq k}$, and $\underline{w_k}$ as in \hyperref[cons:ll]{Construction~\ref*{cons:ll}}, and define $f_{\leq k}$ similarly. We first show by induction on $k$ if the labels of $e$ and $f$ are the same for all $i\leq k$, then 
    \[LL_{\underline{x_{\leq k}}, e_{\leq k}}(b_{\underline{x_{\leq k}},f_{\leq k}})=u_{\underline{w_k}}.\]
    If the common label at $k$ is $U$, then \[b_{\underline{x_{\leq k}},f_{\leq k}}=b_{\underline{x}_{\leq k-1},\underline{f}_{\leq k-1}}
\otimes (1\underset{s_k}\vert 1).\] Then when $e_k=0$, then
\begin{align*}
    LL_{\underline{x_{\leq k}}, e_{\leq k}}(b_{\underline{x_{\leq k}},f_{\leq k}})&=
LL_{\underline{x_{\leq k-1}}, e_{\leq k-1}}(b_{\underline{x_{\leq k-1}},f_{\leq k-1}})\otimes \text{end}_{s_k}(1\underset{s_k}\vert 1)\\
&= u_{\underline{w_{k-1}}}\otimes\text{end}_{s_k}(1\underset{s_k}\vert 1)\\
&=u_{\underline{w_{k-1}}}\otimes 1\\
&=u_{\underline{w_k}},
\end{align*} and when $e_k=1$,
\begin{align*}
LL_{\underline{x_{\leq k}}, e_{\leq k}}(b_{\underline{x_{\leq k}},f_{\leq k}})&=\text{rex}\big(
LL_{\underline{x_{\leq k-1}}, e_{\leq k-1}}(b_{\underline{x_{\leq k-1}},f_{\leq k-1}})\otimes (1\underset{s_k}\vert 1)\big)\\&=\text{rex}\big(u_{\underline{w_{k-1}}}\otimes (1\underset{s_k}\vert 1)\big)\\&=u_{\underline{w}_k}.
\end{align*}
If the common label at $k$ is $D$, then
\[b_{\underline{x_{\leq k}},f_{\leq k}}=b_{\underline{x_{\leq k-1}},f_{\leq k-1}}
\otimes (\frac{1}{2}x_{s_k}\underset{s_k}\vert 1).\]
Let $(t_1,\ldots,t_{p-1},s_k)$ be a reduced expression $w_{k-1}$. Then when $e_k=0,$
\begin{align*}
    LL_{\underline{x_{\leq k}}, e_{\leq k}}(b_{\underline{x_{\leq k}},f_{\leq k}})&=\text{rex}\Bigl(
(\text{Id}_{BS(t_1\cdots t_{p-1})}\otimes \text{merge}_{s_k})
\bigl(
\text{rex}(LL_{\underline{x_{\leq k-1}}, e_{\leq k-1}}(b_{\underline{x_{\leq k-1}},f_{\leq k-1}}))
\otimes(\frac{1}{2}x_{s_k}\underset{s_k}\vert 1)\bigr)\Bigr)\\&=\text{rex}\Bigl(
(\text{Id}_{BS(t_1\cdots t_{p-1})}\otimes \text{merge}_{s_k})
\bigl(u_{(t_1,\ldots,t_{p-1},s_k)}
\otimes(\frac{1}{2}x_{s_k}\underset{s_k}\vert 1)\bigr)\Bigr)\\
&=\text{rex}\Bigl(
u_{(t_1,\ldots,t_{p-1})}
\otimes\text{merge}_{s_k}(1\underset{s_k}\vert \frac{1}{2}x_{s_k}\underset{s_k}\vert1)
\Bigr)\\
&=\text{rex}\Bigl(u_{(t_1,\ldots,t_{p-1})}
\otimes
\bigl(\partial_{s_k}(\frac{1}{2}x_{s_k})\underset{s_k}\vert1\bigr)
\Bigr)\\&=\text{rex}\Bigl(u_{(t_1,\ldots,t_{p-1})}
\otimes
\bigl(1\underset{s_k}\vert1\bigr)
\Bigr)\\&=u_{\underline{w_k}},
\end{align*}
and when $e_k=1$,
\begin{align*}
    LL_{\underline{x_{\leq k}}, e_{\leq k}}(b_{\underline{x_{\leq k}},f_{\leq k}})&=\text{rex}\Bigl((\Id_{BS(t_1\cdots t_{p-1})}\otimes\text{ev}_{s_k})\bigl(\text{rex}(LL_{\underline{x_{\leq k-1}}, e_{\leq k-1}}(b_{\underline{x_{\leq k-1}},f_{\leq k-1}}))\otimes (\frac{1}{2}x_{s_k}\underset{s_k}\vert 1)\bigr)\Bigr)\\
    &=\text{rex}\Bigl((\Id_{BS(t_1\cdots t_{p-1})}\otimes\text{ev}_{s_k})\bigl(u_{(t_1, \ldots t_{p-1}, s_k)}\otimes (\frac{1}{2}x_{s_k}\underset{s_k}\vert 1)\bigr)\Bigr)\\
    &=\text{rex}\Bigl(u_{(t_1, \ldots t_{p-1})}\otimes \text{ev}_{s_k}(1\underset{s_k}\vert\frac{1}{2}x_{s_k}\underset{s_k}\vert 1)\bigr)\Bigr)\\
    &=\text{rex}\Bigl(u_{(t_1, \ldots t_{p-1})}\otimes \partial_{s_k}(\frac{1}{2}x_{s_k})\Bigr)\\
    &=\text{rex}\Bigl(u_{(t_1, \ldots t_{p-1})}\otimes 1\Bigr)\\
    &=u_{\underline{w_k}}.
\end{align*}
Therefore by induction, $LL_{\x, e}(b_{\x, e})=u_{\w}$. Now assume $f\prec e$. Let $k$ be such that the labels of $e$ and $f$ are the same for all $i<k$ and the label of $e$ at $k$ is D and the label of $f$ at $k$ is U. Then \[b_{\underline{x_{\leq k}}, f_{\leq k}}=b_{\underline{x_{\leq k-1}}, f_{\leq k-1}}\otimes(1\underset{s_k}\vert 1).\]
We take $(t_1\ldots t_{p-1}, s_k)$ a reduced expression of $w_{k-1}$. For $e_k=0,$
\begin{align*}
    LL_{\underline{x_{\leq k}}, e_{\leq k}}(b_{\underline{x_{\leq k}}, f_k})&=\text{rex}\Bigl((\Id_{BS(t_1\cdots t_{p-1})}\otimes\text{merge}_{s_k})\bigl(\text{rex}(LL_{\underline{x_{\leq k-1}}, e_{\leq k-1}}(b_{\underline{x_{\leq k-1}},f_{\leq k-1}}))\otimes (1\mid 1)\bigr)\Bigr)\\&=\text{rex}\Bigl(
u_{(t_1,\ldots,t_{p-1})}
\otimes\text{merge}_{s_k}(1\underset{s_k}\vert 1\underset{s_k}\vert1)
\Bigr)\\&=\text{rex}\Bigl(
u_{(t_1,\ldots,t_{p-1})}
\otimes(0\underset{s_k}\vert1)
\Bigr)\\&=0,
\end{align*}
and for $e_k=1$,
\begin{align*}
    LL_{\underline{x_{\leq k}}, e_{\leq k}}(b_{\underline{x_{\leq k}}, f_k})&=\text{rex}\Bigl((\Id_{BS(t_1\cdots t_{p-1})}\otimes\text{ev}_{s_k})\bigl(\text{rex}(LL_{\underline{x_{\leq k-1}}, e_{\leq k-1}}(b_{\underline{x_{\leq k-1}},f_{\leq k-1}}))\otimes (1\mid 1)\bigr)\Bigr)\\&=\text{rex}\Bigl(
u_{(t_1,\ldots,t_{p-1})}
\otimes\text{ev}_{s_k}(1\underset{s_k}\vert 1\underset{s_k}\vert1)
\Bigr)\\&=\text{rex}\Bigl(
u_{(t_1,\ldots,t_{p-1})}
\otimes(0)
\Bigr)\\&=0.
\end{align*}
Since $LL_{\x, e}$ factors through $LL_{\underline{x_{\leq k}}, e_{\leq k}}$, we get $LL_{\x, e}(b_{\x, f})=0$ when $f\prec e$.
\end{proof}
\begin{thm}[Abe's Theorem 3.12 in \cite{Abe_2021}]
    \label{thm:light-leaf-basis}
     Fix expression $\x$, word $w\in W$, and reduced expression $\w=(s_1, s_2, \ldots, s_r)$ for $w$. Define the $\mathcal{C}$-morphism $\varphi_{\w}: BS(\w)\rightarrow R_w$ by \[f_0\otimes_{R^{s_1}} f_1\otimes_{R^{s_2}} f_2\cdots \otimes_{R^{s_r}} f_r\mapsto f_0s_1(f_1)s_1s_2(f_2)\cdots (s_1s_2\cdots s_r)(f_r).\]
    \begin{enumerate}
        \item The left-module $BS(\x)^w$ has (as a left $R$-module) basis $\{b_{\x,e}^w\mid \x^e=\w\}$, where $b_{\x,e}^w$ denotes the image of $b_{\x, e}\otimes 1$ under the projection $BS(\x)\otimes Q\rightarrow BS(\x)^w_Q$.
        \item The left-module $BS(\x)^w$ is free and has rank equal to the number of $e$ such that $\x^e=\w$.
        \item The morphisms $\{\varphi_{\w}\circ LL_{\x, e}\mid \x^e=\w\}$ form a basis of $\text{Hom}_\mathcal{C}(BS(\underline{x}), R_w)$ (as a left $R$-module).
    \end{enumerate}
\end{thm}
\begin{proof}
    First, to check that $\varphi_{\w}$ is a morphism in $\mathcal{C}$, it suffices to check that $\varphi_{\w}$ is a $(R, R)$-bimodule homomorphism, and the $Q$-basis elements for $BS(\w)\otimes Q$ obtained by successively tensoring the $Q$-basis $\{c_{s_i}, d_{s_i}\}$ for $BS(s_i)$ sends every $Q$-basis element except the sole $w$-twisted $d_{s_1}\otimes d_{s_2}\otimes\cdots\otimes d_{s_r}$ to 0. Then, by \hyperref[prop:LLmaps]{Proposition~\ref*{prop:LLmaps}},
    \[\varphi_{\w}(LL_{\x, e}(b_{\x, f}))=\begin{cases}
        1 & f=e\\
        0 & f\prec e
    \end{cases},\]
    inducing $\psi_e: BS(\underline{x})^w\rightarrow R_w$ with 
    \[\psi_e(b_{\x, f}^w)=\begin{cases}
        1 & f=e\\
        0 & f\prec e
    \end{cases}.\]
    Note that $\prec$ is a finite total ordering, so inductively we can define $\mathcal{C}$-homomorphisms $\psi'_e\in \psi_e+\sum\limits_{e'\succ e}R\psi_{e'}$ so that $\psi'_e(b_{\x, f}^w)=\begin{cases}
        1 & e=f\\
        0 &e\neq f
    \end{cases}$. Thus it follows that the $b_{\x, e}^w$ are $R$-independent. Moreover, $m\mapsto \sum\limits_{\x^e=\w}\psi'_e(m)b_{\x, e}^w$ gives a splitting of the embedding $\bigoplus\limits_{\x^e=\w}Rb_{\x, e}^w\hookrightarrow BS(\x)^w$. Therefore we can write $BS(\x)^w=(\bigoplus\limits_{\x^e=\w}Rb_{\x, e}^w)\oplus N$. By the localized decomposition from \hyperref[lem:csdsbasis]{Lemma~\ref*{lem:csdsbasis}},\[\text{dim}_Q\big((\bigoplus\limits_{\x^e=\w}Rb_{\x, e}^w)\otimes Q\big)=\#\{e\vert \x^e=w\}=\text{dim}_Q(BS(\x)^w\otimes Q),\]
    giving $N\otimes_R Q=0$. As $N\subseteq BS(\x)^w\subseteq BS(\x)^w_Q$ is torsion-free, this gives $N=0$. Thus (1) and (2) follow.
    
    Since $\{b_{\x,e}^w\mid \x^e=\w\}$ is a left $R$-basis of $BS(\x)^w$, $\{\psi'_e\mid\x^e=\w\}$ is a left $R$-basis for $\text{Hom}_R(BS(x)^w, R_w)$. Since $\psi'_e\in \psi_e+\sum\limits_{e'>e}R\psi_{e'}$, $\{\psi_e\mid\x^e=\w\}$ is also a left $R$-basis of $\text{Hom}_R(BS(x)^w, R_w)\cong\text{Hom}_\mathcal{C}(BS(\x), R_w)$. Thus (3) follows.
\end{proof}
\begin{cor}
    $\text{Hom}_{\mathcal{C}}(BS(\underline{x}), R)$ has a left $R$-basis given by $\{LL_{\x, e}\mid \x^e=\id\}$. This is the second property of light leaves.
\end{cor}
\begin{proof} 
    This is directly applying (3) of \hyperref[thm:light-leaf-basis]{Theorem~\ref*{thm:light-leaf-basis}}, taking $w=\id$.
\end{proof}

\subsection{The Adjunction Map}
\newtheoremstyle{manualtheorem}
  {\topsep}      
  {\topsep}      
  {\itshape}     
  {}             
  {\bfseries}    
  {.}            
  { }            
  {\thmname{#1}\thmnote{\textbf{ #3}}}

\theoremstyle{manualtheorem}
\newtheorem*{theorem*}{Theorem}
\begin{theorem*}[4.3]
    For expressions $\w$ and $\x$, \[\text{Hom}_{\mathcal{C}}(BS(\w), BS(\x)\otimes B_s)\cong \text{Hom}_{\mathcal{C}}(BS(\w)\otimes B_s, BS(\x)).\]
\end{theorem*}

\begin{proof}
We have the adjunction map
    $A: \text{Hom}_{\mathcal{C}}(BS(\w), BS(\x)\otimes B_s)\rightarrow  \text{Hom}_{\mathcal{C}}(BS(\w)\otimes B_s, BS(\x))$
    by \[A(F)=(\Id_{BS(\x)}\otimes\text{ev}_s)\circ (F\otimes\Id_{B_s}),\]
and propose the inverse map
    \[A^{-1}: \text{Hom}_{\mathcal{C}}(BS(\w)\otimes B_s, BS(\x))\rightarrow \text{Hom}_{\mathcal{C}}(BS(\w), BS(\x)\otimes B_s)\]
    defined by \[A^{-1}(G)=(G\otimes\Id_{B_s})\circ(\Id_{BS(\w)}\otimes\text{coev}_s).\]
We now check that these are indeed inverses:
    \begin{align*}
        A^{-1}(A(F))&= (\big((\Id_{BS(\x)}\otimes\text{ev}_s)\circ (F\otimes\Id_{B_s})\big)\otimes\Id_{B_s})\circ(\Id_{BS(\w)}\otimes\text{coev}_s)\\
        &=(\Id_{BS(\x)}\otimes\text{ev}_s\otimes\Id_{B_s})\circ (F\otimes\Id_{B_s}\otimes\Id_{B_s})\circ(\Id_{BS(\w)}\otimes\text{coev}_s).
    \end{align*}
For $m\in BS(\w)$, $(F\otimes\Id_{B_s}\otimes\Id_{B_s})\circ(\Id_{BS(\w)}\otimes\text{coev}_s)$ maps $m\in BS(\w)$ (seen as $m\otimes1$ in $BS(\w)\otimes R$) to 
\[\frac{1}{2}F(m)\otimes(x_s\underset{s}\vert1\underset{s}\vert1+1\underset{s}\vert1\underset{s}\vert x_s).\]
Since $\{1\underset{s}\vert1, 1\underset{s}\vert x_s\}$ span $B_s$ as an $R$ left-module, we may write $F(m)\in BS(\x)\otimes B_s$ as \[F(m)=y_1\otimes(1\underset{s}\vert1)+y_2\otimes(1\underset{s}\vert x_s)\]
\vspace{-0.2cm}
for some $y_1, y_2\in BS(\x)$. 
Observe that
\begin{align*}&(\Id_{BS(\x)}\otimes\text{ev}_s\otimes\Id_{B_s})\big((y_1\otimes(1\underset{s}\vert 1))\otimes(x_s\underset{s}\vert1\underset{s}\vert1+1\underset{s}\vert1\underset{s}\vert x_s)\big)\\=&\text{ }y_1\otimes\text{ev}_s(1\underset{s}\vert x_s\underset{s}\vert1)\otimes(1\underset{s}\vert 1)+y_1\otimes\text{ev}_s(1\underset{s}\vert1\underset{s}\vert1)\otimes(1\underset{s}\vert x_s)\\
=&\text{ }y_1\otimes 2\otimes(1\underset{s}\vert 1)+y_1\otimes 0\otimes(1\underset{s}\vert x_s)\\
=&\text{ }2y_1\otimes(1\underset{s}\vert1),
\end{align*}
and 
\vspace{-0.2cm}
\begin{align*}
    &(\Id_{BS(\x)}\otimes\text{ev}_s\otimes\Id_{B_s})\big((y_2\otimes(1\underset{s}\vert x_s))\otimes(x_s\underset{s}\vert1\underset{s}\vert1+1\underset{s}\vert1\underset{s}\vert x_s)\big)\\=&\text{ }y_2\otimes\text{ev}_s(1\underset{s}\vert x_s^2\underset{s}\vert1)\otimes(1\underset{s}\vert 1)+y_2\otimes\text{ev}_s(1\underset{s}\vert x_s\underset{s}\vert1)\otimes(1\underset{s}\vert x_s)\\
=&\text{ }y_2\otimes 0\otimes (1\underset{s}\vert 1)+y_2\otimes 2\otimes (1\underset{s}\vert x_s)\\
=&\text{ }2y_2\otimes(1\underset{s}\vert x_s),
\end{align*}
and so 
\begin{align*}
    A^{-1}(A(F))(m)&=\frac{1}{2}(2y_1\otimes(1\underset{s}\vert1)+2y_2\otimes(1\underset{s}\vert x_s))\\
    &=y_1\otimes(1\underset{s}\vert1)+y_2\otimes(1\underset{s}\vert x_s)\\
    &=F(m),
\end{align*}
and therefore $A^{-1}\circ A$ is the identity on $\text{Hom}_{\mathcal{C}}(BS(\w), BS(\x)\otimes_R B_s)$.
Similarly, we consider $A\circ A^{-1}$:
\begin{align*}
        A(A^{-1}(G))&=(\Id_{BS(\x)}\otimes\text{ev}_s)\circ (\big((G\otimes\Id_{B_s})\circ(\Id_{BS(\w)}\otimes\text{coev}_s)\big)\otimes\Id_{B_s})\\
        &=(\Id_{BS(\x)}\otimes\text{ev}_s)\circ(G\otimes\Id_{B_s}\otimes \Id_{B_s})\circ(\Id_{BS(\w)}\otimes\text{coev}_s\otimes\Id_{B_s}).
    \end{align*}
Once again, every element of $BS(\w)\otimes R\otimes B_s=BS(\w)\otimes B_s$ can be seen as $y_1\otimes(1\underset{s}\vert1)+y_2\otimes(1\underset{s}\vert x_s)$ for some $y_1, y_2\in BS(\w)$. We compute
\begin{align*}
    &y_1\otimes(1\underset{s}\vert1)+y_2\otimes(1\underset{s}\vert x_s)\\
    \xrightarrow{\Id_{BS(\w)}\otimes\text{coev}_s\otimes\Id_{B_s}}&\frac{1}{2}\big(y_1\otimes(x_s\underset{s}\vert1\underset{s}\vert1+1\underset{s}\vert1\underset{s}\vert x_s)\otimes(1\underset{s}\vert 1)+y_2\otimes(x_s\underset{s}\vert1\underset{s}\vert1+1\underset{s}\vert1\underset{s}\vert x_s)\otimes(1\underset{s}\vert x_s)\big)\\
    \xrightarrow{G\otimes\Id_{B_s}\otimes \Id_{B_s}}&\frac{1}{2}\big(G(y_1\otimes x_s\underset{s}\vert 1)\otimes (1\underset{s}\vert 1\otimes 1\underset{s}\vert 1)+G(y_1\otimes 1\underset{s}\vert 1)\otimes (1\underset{s}\vert x_s\otimes 1\underset{s}\vert 1)\\&+G(y_2\otimes x_s\underset{s}\vert 1)\otimes (1\underset{s}\vert 1\otimes 1\underset{s}\vert x_s)+G(y_2\otimes 1\underset{s}\vert 1)\otimes (1\underset{s}\vert x_s\otimes 1\underset{s}\vert x_s)\big)\\\xrightarrow{\Id_{BS(\x)}\otimes\text{ev}_s}&\frac{1}{2}\big(2G(y_1\otimes 1\underset{s}\vert 1)+2G(y_2\otimes 1\underset{s}\vert 1)x_s\big)\\
    =&\text{ }G(y_1\otimes (1\underset{s}\vert 1)+y_2\otimes (1\underset{s}\vert x_s)),
\end{align*}
so indeed $A\circ A^{-1}$ is the identity on $\text{Hom}_{\mathcal{C}}(BS(\w)\otimes B_s, BS(\x))$. 
\end{proof}
\end{document}